\documentclass{amsart}
\usepackage{amsmath,amssymb,colordvi,verbatim}
\usepackage{tikz}       
\usetikzlibrary{arrows.meta, decorations.markings} 
\usepackage{multicol}
\usepackage[utf8]{inputenc}
\usepackage{multicol}
\newtheorem{theorem}{Theorem}
\newtheorem{corollary}[theorem]{Corollary}
\newtheorem{lemma}[theorem]{Lemma}
\newtheorem{example}[theorem]{\it Example}
\newtheorem{proposition}[theorem]{Proposition}
\newtheorem{definition}[theorem]{Definition}

\newtheorem{remark}[theorem]{\it Remark}

\newcommand{\Log}{\operatorname{Log}}

\newcommand{\C}{\mathbb{C}}
\newcommand{\D}{\mathcal{D}}
\newcommand{\N}{\mathbb{N}}
\newcommand{\R}{\mathbb{R}}
\newcommand{\Z}{\mathbb{Z}}
\newcommand{\logF}{\log_{F}}
\newcommand{\logN}{\log_{N}}

\makeatletter
\@namedef{subjclassname@2020}{%
  \textup{2020} Mathematics Subject Classification}
\makeatother

\begin{document}

\title[Logarithm of an unbounded linear operator]
{Logarithm of a generator of a semigroup of linear operators.}

\author{Luciano Abadias}
\address{Universidad de Zaragoza, Departamento de Matem\'aticas, Instituto Universitario de Matem\'aticas y
Aplicaciones, 50009 Zaragoza, Spain.}
\email{labadias@unizar.es}

\author{Rodrigo Ponce}
\address{Universidad de Talca, Instituto de Matem\'aticas, Casilla 747, Talca-Chile.}
\email{rponce@utalca.cl}

\author{Henry Tocagon}
\address{Universidad de Talca, Instituto de Matem\'aticas, Casilla 747, Talca-Chile.}
\email{henry.tocagon@utalca.cl}

\thanks{R. Ponce is partially supported by ANID (Chile) through Fondecyt Regular N$^\circ$1251151, and H. Tocagon is supported by  ANID (Chilean Agency of Research and Development) under Beca Doctorado Nacional 21261257.}


\date{\today}



\begin{abstract}
For a given closed linear operator $A$ in a Banach space $X$ that generates a $C_0$-semigroup $\{T(t)\}_{t\geq 0},$ we introduce a definition of $\log_F(A)$ using a Frullani representation given in terms of $T(t)$ using the closure of the operator 
\begin{equation*}
	L_Fx:=\int_0^\infty\frac{e^{-t}x-T(t)x}{t}dt,\quad x\in \D_{\log}(A),
\end{equation*}
in certain domain $\D_{\log}(A).$ This representation allows to obtain algebraic properties of $\log_F(A)$ and  recover the classical pointwise logarithmic Laplacian on $\R^N.$
\end{abstract}

\maketitle

\section{Introduction}


The notion of fractional powers of linear operators was firstly introduced by Bochner in 1949 (\cite{Bo-49}) and Feller in 1952 (\cite{Fe-52}) for the Laplacian operator. Later, Balakrishnan  in 1960 (\cite{Ba-60}) uses the $C_0$-semigroups of linear operators to define, for a given $0<\alpha<1,$ the fractional power of $A$ as
\begin{equation}\label{Eq1}
A^\alpha:=\frac{1}{\Gamma(-\alpha)}\int_0^\infty (T(t)-I)\frac{dt}{t^{\alpha+1}},
\end{equation}
where $-A$ is the generator of the $C_0$-semigroup $\{T(t)\}_{t\geq 0}$ in a Banach space $X.$ Next, H. Komatsu in 1966 (\cite{Ko-66}) uses a different method (but equivalent to the work of Balakrishnan) to define fractional powers of closed linear operators $A$ in a Banach space $X$ with its resolvent set containing $(-\infty,0)$ and such that $\{\lambda(\lambda+A)^{-1}: 0<\lambda<\infty\}$ is a bounded set. Concretely, H. Komatsu defines $(-A)^\alpha$ as
\begin{equation*}
A^\alpha x= \frac{\sin(\alpha\pi)}{\pi}\int_0^\infty \lambda^{\alpha-1}(\lambda+A)^{-1}Axd\lambda,
\end{equation*}
for any $x\in D(A).$

Fractional powers of closed linear operators have gained a considerable attention in the last decades, and the fractional powers of the Laplacian (or the discrete Laplacian) is one of the most important examples in the literature. For a given $0<s<1,$ the fractional powers of the Laplacian can be defined, by using the semigroup method, as
\begin{equation*}
(-\Delta)^s u(x):=\frac{1}{\Gamma(-s)}\int_0^\infty (e^{t\Delta}-I)u(x)\frac{dt}{t^{s+1}}.
\end{equation*}
Similar definition holds for fractional powers of the discrete Laplacian (see for instance \cite{Ci-Ro-St-To-Va-18}).  With the help of the heat semigroup kernel, one can obtain the well-known formula in $\mathbb{R}^N$
\begin{equation*}
(-\Delta)^s u(x):=c_{N,s}\int_{\mathbb{R}^N} \frac{u(x)-u(y)}{|x-y|^{N+2s}}dy,
\end{equation*} where $c_{N,s}=2^{2s}\pi^{-\frac{N}{2}}s\frac{\Gamma\left(\frac{N+2s}{2}\right)}{\Gamma(1-s)}.$ We notice here that, these definitions depend, in an essential way, on the fact that the Laplacian generates a $C_0$-semigroup.

On the other hand, the first definition of the logarithm of a closed linear operators goes back to Nollau in 1969, see \cite{No-69}. In that paper, the author defines $\log_N(A)$ as the closure of the operator 
\begin{equation}\label{EqDefNollau}
N_0x:=\int_0^\infty (A-I)(\lambda+A)^{-1}x\frac{d\lambda}{1+\lambda},
\end{equation}
for any $x\in D(A).$

Next, Okawaza in \cite{Ok-00} present a different method to construct logarithms for $m$-accretive operators $A$ in Hilbert spaces. In this case, $\log(A)$ is defined as $\log(A)=\log(I+A)-\log(I+A^{-1})$ for  invertible operators $A.$ Later, M. Haase in \cite{Ha-03} uses functional calculus for sectorial operators to define $\log(A)$ as $\log(A):=(\log z)(A),$ where $A\in {\rm Sect}(\omega)$ is a sectorial operator and the function $\log(z)$ belongs to certain class $\mathcal{B}(S_\phi)$ of holomorphic functions with $\omega<\phi<\pi$ and $0<\omega\leq\pi.$ More recently, H. Chen and T. Weth  introduced in \cite{Ch-We-19} the concept of the {\em logarithmic Laplacian} on bounded domains as $\log(-\Delta):=\partial_s ((-\Delta)^s)|_{s=0}.$ In this case, $\log(-\Delta)u$ is given by
\begin{equation}\label{EqLogChenWeth}
\log(-\Delta)u(x)=c_N\int_{\R^N}\frac{u(x)1_{B_1(x)}(y)-u(y)}{|x-y|^N}+\rho_N u(x), \quad u\in C_c(\mathbb{R}^N),
\end{equation}
where $c_N=\pi^{-\frac{N}{2}}\Gamma(\frac{N}{2}),$ $\rho_N=2\log 2+\psi(\frac{N}{2})-\gamma,$ and $\gamma$ is the Euler-Mascheroni constant and $\psi$ is the Digamma function. See also \cite{Ch-Ch-Ha-26,Dy-Ja-Sk-26} for recent works.

On the other hand, a known property in the literature for the fractional Laplacian in the Euclidean space $\mathbb{R}^N$ is that any regular solution $u$ to the fractional Helmholtz equation $(-\Delta)^s u = \lambda^s u$ for a fixed power $s \in (0, 2)$ also satisfies $(-\Delta)^r u = \lambda^r u$ for all other powers $r > 0,$ as well as the logarithmic equation $\log(-\Delta)u = (\log \lambda)u.$ However, the proofs of this equivalence relied heavily on toolsets specific to $\mathbb{R}^N$ namely the Fourier transform and the Caffarelli-Silvestre extension problem. 

The above references show that there is several definitions of $\log(A)$ according to the properties of $A.$ Although semigroups of linear operators in Banach spaces are an important tool to study linear and nonlinear differential equations, and the formula \eqref{Eq1} has been very useful to study problems involving fractional powers of closed linear operators, there is no a general formula analogous to \eqref{Eq1} in the literature to study problems involving $\log(A)$ where $A$ is the generator of a $C_0$-semigroup.

Very recently, R. Chen in \cite{Ch-25} define the logarithmic
Laplacian $\log(-\Delta)$  on general complete Riemannian manifolds via spectral calculus and the heat semigroup, obtaining a representation of $\log(-\Delta)$ in terms of the Frullani integral
(\cite[Formula 3.434.2]{Gr-Ry-00})
\begin{equation}\label{Eq2A}
	\log\left(\nu\right)=\int_0^\infty \frac{e^{-t}-e^{-\nu t}}{t}dt,\quad  {\rm Re}(\nu)>0.
\end{equation}
Concretely, R. Chen shows that $\log(-\Delta)$ is given by
\begin{equation}\label{LogChen}
	\log(-\Delta)u=\int_0^\infty \frac{e^{-t}Qu -e^{t\Delta}Qu}{t}dt,
\end{equation}
where $u\in H^{\log}(M),$ $Q=I-P_0,$ $P_0=E(\{0\})$ denote the orthogonal projection onto $\ker(-\Delta),$ $E$ is the  spectral resolution of
the nonnegative self-adjoint operator $-\Delta,$ $e^{t\Delta}$ is the semigrpup generated by $-\Delta,$ and $H^{\log}(M)$ is a function space defined on a complete  Riemannian manifolds $M.$ Additionally, the author finds a pointwise representation of $\log(-\Delta)u(x)$ for $u\in C_c^\beta(\R^N)$ similarly to \eqref{EqLogChenWeth}. We observe that this paper gives a connection between the logarithmic
Laplacian $\log(-\Delta)$ and the $C_0$-semigroup $\{e^{t\Delta}\}_{t\geq 0}.$

Simultaneously, in \cite{Bi-Gr-St-26}, A. Biswas, J. Groszkiewicz and P. Stinga, study the relationship between fractional powers of nonnegative operators and their logarithms. More concretely, the authors show that the existence of a solution $u$ to the fractional Helmholtz equation $A^s u =(\lambda ^s)u$ is equivalent to the existence of a solution to the logarithmic Helmholtz equation $\log(A)u=(\log \lambda)u,$ where $A$ is a nonnegative, linear operator on a Banach space $X.$ The authors show that this equivalence is neither restricted to the Laplacian nor dependent on Fourier transform techniques. Instead, it is a general, purely structural property that holds for any nonnegative linear operator on an arbitrary Banach space. Additionally, they prove that if $-A$ generates a $C_0$-semigroup $\{T(t)\}_{t\geq 0}$ in $X,$ then $\log(A)$ can be written using the Frullani integral as
\begin{equation}\label{LogStinga}
\log(A)u = \lim_{s \to 0} \frac{1}{\Gamma(1-s)} \int_0^\infty \frac{e^{-t}u - T(t)u}{t^{1+s}} \, dt = \int_0^\infty \frac{e^{-t}u - T(t)u}{t}dt.
\end{equation}

Thus, the works in \cite{Bi-Gr-St-26} and \cite{Ch-25}  find connections between $\log(A)$ and the semigroup generated by the operator $A.$

In this paper, and motivated by the numerical identity \cite[Formula 3.434.2]{Gr-Ry-00} (known also as Frullani integral)
\begin{equation}\label{Eq2}
\log\left(\frac{\nu}{\mu}\right)=\int_0^\infty \frac{e^{-\mu t}-e^{-\nu t}}{t}dt,\quad {\rm Re}(\mu)>0, {\rm Re}(\nu)>0, 
\end{equation}
and the results in \cite{Bi-Gr-St-26} and \cite{Ch-25}  we introduce a definition of $\log_F(A)$ similarly to \eqref{LogStinga}. 
We  assume that $-A$ generates a $C_0$ semigroup $\{T(t)\}_{t\geq 0}$ in a Banach space $X.$  Then $\log_F(A)$ is defined as the closure of the operator 
\begin{equation*}
	L_Fx:=\int_0^\infty\frac{e^{-t}x-T(t)x}{t}dt,\quad x\in \D_{\log}(A),
\end{equation*}
in certain domain $\D_{\log}(A),$ that is, $\logF(A):=\overline{L_F}$ in the following cases:
\begin{enumerate}
	\item  $-A$ is the generator of a $C_0$-semigroup $\{T(t)\}_{t\geq 0}$ with $\|T(t)\|\leq Me^{-\omega t},$ with $M\geq 1,$ $\omega>0;$
	\item  $A\in\mathcal{B}(X)$ and $\sigma(A)\subset\C_+,$ and 
	\item  	$-A$ generate a $C_0$-semigroup $\{T(t)\}_{t\geq 0}$ with
	$\C_+\subseteq\rho(-A)$ in a Banach space $X$ with  Fourier type $p\in[1,2]$ and
	\begin{equation*}
		\|(\lambda+A)^{-1}\|\le C\bigl(1+|\lambda|\bigr)^{\beta}\quad \lambda\in\C_+,
	\end{equation*}
	for some $\beta>0.$
\end{enumerate}
We show that if $A$ generates an exponentially stable $C_0$-semigroup, then the definition of $\log_F(A)$ introduced in this paper corresponds exactly to the definition given by Nollau in \cite{No-69}. 

We note that our approach makes it possible to obtain:
\begin{enumerate}
	\item A simple proof of $\log_N(A)=\log_F(A)$ for operators $A$  generating uniformly stable $C_0$-semigroups (see Theorem \ref{Th2.0}).
	\item An explicit expression for $\log_F(\log_F(A))$ (see Corollary \ref{Corollary2}).
	\item A Frullani type representation of $\log_F(AB^{-1})$ and $\log_F(AB)$ (see Theorems \ref{Theorem3-Product} and \ref{Th3.1}).
	\item An expression to the logarithm of the semigroup, that is, to $\log_F(T(k))$ (see Theorem \ref{Th4.1}).
	\item Recover logarithmic Laplacian $\log(-\Delta)$ given in \eqref{EqLogChenWeth} from the definition of $\log_F(-\Delta)$ (see Theorem  \ref{Th11}).
	\item The identity $			\log_F\bigl((-\Delta)^s\bigr)=s\log_F(-\Delta)$ for the fractional Laplacian $(-\Delta)^s$ for $0<s<1$ (see Theorem \ref{ThFracLap}).
\end{enumerate}

The paper is organized as follows. In Section \ref{Sect2} we give the definition of the logarithm of a generator of a $C_0$-semigroup. Here we study the cases when $A$ is bounded and $A$ generates a uniformly exponentially stable $C_0$-semigroup. Additionally, we study some properties of $\log_F(A)$ and its connections with $A^{-s}.$ 
In Section \ref{Sect3} we obtain some algebraic properties of $\log_F(A)$ in terms of its Frullani representation. The next Section focuses on the logarithm of $T(t).$ Here we prove that the Frullani integral of the bounded operator $T(k)$ converges absolutely on the whole space $X$ and equals $-kA$ if and only if $A$ is a bounded operator whose spectrum lies in a suitable horizontal strip. We also show that, when the integral is only required to converge on a dense subspace (as in Definition \ref{Def1}), the identity $\log_F(T(k))=-kA$ may hold for unbounded operators $A.$ In Section \ref{Sect5}, we show that $\log_F(A)$ can be defined under weaker assumptions on $A$ but some additional properties of the Banach $X.$ Finally, in Section \ref{Sect6} we show the equivalence between the logarithmic Laplacian $\log(-\Delta)$ given in \eqref{EqLogChenWeth} and $\log_F(-\Delta)$ in the space $X=L^2(\R^N).$ Additionally, the identity $\log_F\bigl((-\Delta)^s\bigr)=s\log_F(-\Delta)$ is also given in this section.

\section{Logarithm of a generator of a $C_0$-semigroup.}\label{Sect2}

Let $X$ be a Banach space. By $\mathcal{B}(X)$ we denote the Banach space of all bounded linear operators from $X$ into itself. Given $\lambda\in\rho(A),$ the resolvent operator is defined by $R(\lambda,A)=(\lambda-A)^{-1}.$ Additionally, we will use the following notation:
\begin{equation*}
\C_+:=\{z\in\C:{\rm Re} z>0\},\qquad
S_\theta:=\{z\in\C\setminus\{0\}:|\arg z|<\theta\},
\end{equation*}
where $0<\theta\leq\pi.$ Here $\arg$ is valued in $(-\pi,\pi].$ By $\Log$ we write the principal branch of the logarithm, which is holomorphic on $\C\setminus(-\infty,0].$

We write $\omega_0(T)$ for the growth bound of $\{T(t)\}_{t\geq 0}$ and 
$s(-A)=\sup\{{\rm Re}z: z\in\sigma(-A)\}$ for the spectral bound of its generator.

We use the Riesz-Dunford calculus over cycles. A \emph{cycle} $\Gamma=\gamma_1+\dots+\gamma_N$ is a
 finite sum of closed $C^1$-piecewise paths, with
$\int_\Gamma f\,d\lambda:=\sum_j\int_{\gamma_j}fd\lambda.$ Its \emph{trace} $\Gamma^{*}$ is the
union of the images of the $\gamma_j$, which is a compact set. For $z\notin\Gamma^{*}$ we denote its
\emph{winding number} by
\begin{equation*}
	n(\Gamma,z)=\frac{1}{2\pi i}\int_\Gamma\frac{d\lambda}{\lambda-z}\in\Z.	
\end{equation*}
It is constant on each connected component of $\C\setminus\Gamma^{*}$ and zero on the unbounded one. We notice that cycles, rather than single closed curves, are needed because $\sigma(A)$ may be disconnected or
multiply connected, and because formal sums and negatives of cycles are again cycles. 

We say that
$\Gamma$ is \emph{admissible} for $A$ and an open set $U\supseteq\sigma(A),$ if
$\Gamma^{*}\subseteq U\setminus\sigma(A),$ $n(\Gamma,z)=1$ for $z\in\sigma(A)$ and $n(\Gamma,z)=0$
for $z\notin U.$ In this case, 
\begin{equation*}
	f(A)=\frac{1}{2\pi i}\int_\Gamma f(\lambda)R(\lambda,A)d\lambda,
\end{equation*} 
is independent of the admissible cycle chosen.

Finally, an operator $A$ is {\em nonnegative} if $(-\infty,0]\subset\rho(A)$ and
$\|(\lambda+A)^{-1}\|\le M/(1+\lambda)$ for $\lambda\geq 0.$

We now recall the definition of the logarithm introduced by Nollau in \cite{No-69}. Let $A$ be a nonnegative and densely defined operator. Since $0\in\rho(A),$ we have $D(A^{-1})=X.$ For $x\in D(A)$ and $\lambda\geq 0,$ the identity $A-I=(\lambda+A)-(1+\lambda)I$ gives
\begin{equation}\label{EqNollauIntegrand}
	\frac{(A-I)(\lambda+A)^{-1}x}{1+\lambda}=\frac{1}{1+\lambda}x-(\lambda+A)^{-1}x=\frac{(\lambda+A)^{-1}(A-I)x}{1+\lambda},
\end{equation}
and therefore the norm of this vector is bounded by $M\|(A-I)x\|(1+\lambda)^{-2}.$ Hence, the operator
\begin{equation}\label{EqN0}
	N_0x:=\int_0^\infty \left(\frac{1}{1+\lambda}x-(\lambda+A)^{-1}x\right)d\lambda=\int_0^\infty (A-I)(\lambda+A)^{-1}x\frac{d\lambda}{1+\lambda},\quad x\in D(A),
\end{equation}
is well defined, and the integral converges absolutely. The operator $N_0$ is closable. In fact, the operator
\begin{equation*}
	K:=\int_0^\infty (\lambda+A)^{-1}(I-A^{-1})\frac{d\lambda}{1+\lambda}
\end{equation*}
belongs to $\mathcal{B}(X),$ because $\|(\lambda+A)^{-1}(I-A^{-1})\|\leq M(1+\|A^{-1}\|)(1+\lambda)^{-1},$ and by \eqref{EqNollauIntegrand} we have $A^{-1}N_0x=Kx$ for all $x\in D(A).$ Thus, if $x_n\in D(A),$ $x_n\to 0$ and $N_0x_n\to y,$ then $A^{-1}y=\lim_{n\to\infty}Kx_n=0,$ and therefore $y=0.$ The \emph{Nollau logarithm} of $A$ is the closed operator
\begin{equation*}
	\log_N(A):=\overline{N_0}.
\end{equation*}

By construction, $\log_N(A)x$ is given by \eqref{EqDefNollau} for all $x\in D(A),$ and for every $x\in D(\log_N(A))$ there are $x_n\in D(A)$ with $x_n\to x$ and $N_0x_n\to\log_N(A)x.$

The next two results will be used several times.

\begin{lemma}\label{Lemma10}
	Let $A$ be nonnegative and densely defined, and let $x\in X$ be such that
	\[
	J:=\int_0^\infty\Bigl(\frac{1}{1+\lambda}\,x-(\lambda+A)^{-1}x\Bigr)d\lambda
	\]
	converges absolutely. Then $x\in D(\logN(A))$ and $\logN(A)x=J$.
\end{lemma}

\begin{proof}
	For any $n\in\N,$ define $x_n:=n(n+A)^{-1}x\in D(A).$ The operator $n(n+A)^{-1}$ is bounded and
	commutes with every $(\lambda+A)^{-1}.$ Since bounded operators commute with absolutely convergent Bochner integrals, by \eqref{EqN0} we get
	\begin{equation*}
		\logN(A)x_n=N_0x_n=\int_0^\infty\Bigl(\tfrac{1}{1+\lambda}x_n-(\lambda+A)^{-1}x_n\Bigr)d\lambda
		=n(n+A)^{-1}J.		
	\end{equation*}
	
	Nonnegativity gives $\|n(n+A)^{-1}\|	\le nM/(1+n)\le M$, and for $y\in D(A)$ one has
	$n(n+A)^{-1}y-y=-(n+A)^{-1}Ay\to 0.$ By the uniform boundedness and density of $D(A),$
	$n(n+A)^{-1}\to I$ strongly. Hence $x_n\to x$ and $\log_N(A)x_n\to J$, and since $\log_N(A)$ is
	closed, $x\in D(\logN(A))$ with $\logN(A)x=J.$
\end{proof}

\begin{lemma}\label{LemmaComm}
	Let $A$ be nonnegative and densely defined, and let $R\in\mathcal{B}(X)$ be such that $R(\lambda+A)^{-1}=(\lambda+A)^{-1}R$ for all $\lambda\geq 0.$ Then $R\,D(\log_N(A))\subseteq D(\log_N(A))$ and $\log_N(A)Rx=R\log_N(A)x$ for all $x\in D(\log_N(A)).$
\end{lemma}
\begin{proof}
	Since $RA^{-1}=A^{-1}R,$ the operator $R$ maps $D(A)$ into $D(A),$ and by \eqref{EqN0} we have $N_0Rx=RN_0x$ for all $x\in D(A).$ Let $x\in D(\log_N(A))$ and take $x_n\in D(A)$ with $x_n\to x$ and $N_0x_n\to\log_N(A)x.$ Then $Rx_n\to Rx$ and $N_0Rx_n=RN_0x_n\to R\log_N(A)x.$ As $\log_N(A)$ is closed, we conclude that $Rx\in D(\log_N(A))$ and $\log_N(A)Rx=R\log_N(A)x.$
\end{proof}

Now, we will introduce the notion of logarithm of an operator $A$ that generates a $C_0$-semigroup in a Banach space $X.$ We will use the following hypothesis
\begin{itemize}
	\item [{\bf (H)}] $-A$ is the generator of a $C_0$-semigroup $\{T(t)\}_{t\geq 0}$ with $\|T(t)\|\leq Me^{-\omega t},$ with $M\geq 1,$ $\omega>0.$
	\item [{\bf (Hb)}] $A\in\mathcal{B}(X)$ and $\sigma(A)\subset\C_+.$
\end{itemize}

\begin{definition}\label{Def1}
Let $-A$ be the generator of a $C_0$-semigroup
$\{T(t)\}_{t\geq 0}.$ Define
\begin{equation*}
\mathcal{D}_{\log}(A):=
\left\{
x\in X:
\int_0^\infty
\frac{\|e^{-t}x-T(t)x\|}{t}\,dt<\infty
\right\}.	
\end{equation*}

Put
\begin{equation}\label{LFrunalli}
L_Fx:=\int_0^\infty\frac{e^{-t}x-T(t)x}{t}dt,\quad x\in \D_{\log}(A).
\end{equation}

We say that $A$ \emph{admits a Frullani
	logarithm} if
\begin{enumerate}
	\item[(a)] $\mathcal{D}_{\log}(A)$ is dense in $X$, and
	\item[(b)] $L_F$ is closable.
\end{enumerate}
In that case, we define
\begin{equation*}
\logF(A):=\overline{L_F},\qquad D(\logF(A))=D(\overline{L_F})\supseteq\D_{\log}(A).
\end{equation*}

\end{definition}

Define the following sets
\begin{equation*}
	\D_0:=\left\{x\in X:\int_0^1\|T(t)x-x\|\tfrac{dt}{t}<\infty\right\},\quad \mbox{and}\quad
	\mathcal{S}:=\left\{x\in X:\int_1^\infty \|T(t)x\|\tfrac{dt}{t}<\infty\right\}.
\end{equation*}

\begin{proposition}\label{Prop2.0}
	According to the previous notation, $\D_{\log}(A)=\D_0\cap\mathcal{S}$, 	
	and $\D_0$, $\mathcal{S}$ are subspaces invariant under the $C_0$-semigroup $\{T(t)\}_{t\geq 0}.$
\end{proposition}
\begin{proof}
We first notice that
\begin{equation*}
	\|e^{-t}x-T(t)x\|\leq |e^{-t}-1| \|x\|+\|x-T(t)x\|\quad\mbox{on}\quad (0,1],
\end{equation*}
and
\begin{equation*}
		\|e^{-t}x-T(t)x\|\leq e^{-t}\|x\|+\|T(t)x\|\quad\text{on }[1,\infty).
\end{equation*}
Since 
\begin{equation*}
 \int_0^1\frac{|e^{-t}-1|}{t}dt<\infty\quad\mbox{and}\quad \int_1^\infty\frac{e^{-t}}{t}dt<\infty,
\end{equation*}
 we 
obtain that if $x\in \D_0\cap\mathcal{S},$ then $x\in \D_{\log}(A).$ 

Now, take $x\in \D_{\log}(A).$ Using that
$T(t)x-x=(T(t)x-e^{-t}x)+(e^{-t}x-x),$ for $0<t\leq 1,$ we have $x\in\D_0.$ For $t\geq 1,$ 
we can write $T(t)x=(T(t)x-e^{-t}x)+e^{-t}x,$ which implies that
\begin{equation*}
\left| \|T(t)x\|-\|e^{-t}x-T(t)x\|\right|\leq e^{-t}\|x\|.
\end{equation*}
Thus, $x\in \mathcal{S}.$

To prove the invariance on $x\in \D_0$ we need to prove that $T(s)x\in \D_0$ for all $s\geq 0.$ In fact, as $\|T(t)T(s)x-T(s)x\|\leq \|T(s)\| \|T(t)x-x\|,$ we deduce that $T(s)x\in \D_0$ for all $x\in \D_0.$ Similarly, for any $x\in \mathcal{S}$ and $s\geq 0,$ we notice that
for $r=t+s,$ $\frac{r}{r-s}\leq 1+s,$ which implies that for $r\geq 1+s,$
\begin{equation*}	\int_1^\infty\frac{\|T(t)T(s)x\|}{t}\,dt=\int_{1+s}^\infty\frac{\|T(r)x\|}{r-s}\,dr
	\leq (1+s)\int_{1+s}^\infty\frac{\|T(r)x\|}{r}\,dr, 
\end{equation*}
  and therefore $T(s)x\in\mathcal{S}.$
\end{proof}

\begin{proposition}\label{Prop2.1}
According to the previous notation, $D(A)\subseteq \D_0.$
\end{proposition}
\begin{proof}
	Let $x\in D(A).$ Since $\{T(t)\}_{t\geq 0}$ is a $C_0$-semigroup generated by $-A,$ we have
	$T(t)x-x=-\int_0^t T(s)Axds$ for all $t\geq 0.$ Let $M:=\sup_{s\in[0,1]}\|T(s)\|.$ 
	By the uniform boundedness principle, $M<\infty.$ 
	Additionally, of $0<t\leq 1,$
	\begin{equation*}
		\|T(t)x-x\|\leq \int_0^t \|T(s)Ax\|ds\leq tM\|Ax\|,
	\end{equation*}
	which implies that
	\begin{equation*}
		\int_0^1 \frac{\|T(t)x-x\|}{t}dt\leq M\|Ax\|<\infty,
	\end{equation*}
	that is, $x\in \D_0.$

\end{proof}

\begin{example}\label{Example1}
	Let $X=\ell^2(\N)$ and $Ae_n=a_ne_n$ with $a_n\geq 1.$
	Then $D(A)=\{x\in\ell^2(\N): \sum_{n=1}^\infty a_n^2|x_n|^2<\infty\}$ and the $C_0$-semigroup generated by $-A$ is given by $T(t)e_n=e^{-a_nt}e_n$. Let $x=\sum_{n=1}^\infty x_ne_n$ with $\sum_{n=1}^\infty|x_n|<\infty.$ From $0\leq 1-e^{-a_nt}\leq\min\{a_nt,1\}$ and the triangle inequality in $\ell^2(\N)$ we have
	\begin{equation*}
		\|T(t)x-x\|\leq\sum_{n=1}^\infty|x_n|\left(1-e^{-a_nt}\right)\leq \sum_{n=1}^\infty|x_n|\min\{a_nt,1\},\quad t>0.
	\end{equation*}
	Since $a_n\geq 1,$
	\begin{equation*}
		\int_0^1\frac{\min\{a_nt,1\}}{t}dt=	\int_0^{1/a_n}a_n\,dt+	\int_{1/a_n}^1\frac{dt}{t}=1+\ln a_n,
	\end{equation*}
	and Tonelli's theorem gives
	\begin{equation*}
		\int_0^1\|T(t)x-x\|\,\tfrac{dt}{t}
		\leq\sum_{n=1}^\infty (1+\ln a_n)|x_n|.
	\end{equation*}
	Thus, if $\sum_{n=1}^\infty (1+\ln a_n)|x_n|<\infty$ then $x\in\D_0.$ 
	Now, take $a_n=e^{n}$ and $x_n=n^{-3}.$ Then $\sum_{n=1}^\infty (1+\ln a_n)|x_n|=\sum_{n=1}^\infty (1+n)n^{-3}<\infty,$ while $\sum_{n=1}^\infty a_n^2|x_n|^2=\sum_{n=1}^\infty e^{2n}n^{-6}=\infty.$ We conclude that $D(A)\subsetneq\D_0.$
	
	We also observe that, in this example, the condition $\sum_{n=1}^\infty(\ln a_n)^2|x_n|^2<\infty$ is necessary for $x\in\D_0.$ In fact, Minkowski's integral inequality and the estimate $\int_0^1\frac{1-e^{-a_nt}}{t}dt\geq(1-e^{-1})\int_{1/a_n}^1\frac{dt}{t}=(1-e^{-1})\ln a_n$ give
	\begin{equation*}
		(1-e^{-1})\left(\sum_{n=1}^\infty (\ln a_n)^2|x_n|^2\right)^{1/2}\leq\left(\sum_{n=1}^\infty |x_n|^2\left(\int_0^1\frac{1-e^{-a_nt}}{t}\,dt\right)^{2}\right)^{1/2}\leq \int_0^1\|T(t)x-x\|\,\tfrac{dt}{t}.
	\end{equation*}
\end{example}

\begin{proposition}\label{Prop2.2}
	Assume $M:=\sup_{t\geq 0}\|T(t)\|<\infty.$ Then, the following holds
	\begin{enumerate}
		\item If $x\in\mathcal{S}$, then 	$\lim_{t\to\infty}\|T(t)x\|\log t=0.$
		\item Suppose there are constants $C>0$, $\varepsilon>0$ and $t_0>1$ with		
		\begin{equation*}
			\|T(t)x\|\le C(\log t)^{-1-\varepsilon}\quad\text{for all }t\geq t_0.
		\end{equation*}
		Then $x\in\mathcal{S},$ and
		\begin{equation}\label{Estimate1}
		\int_1^\infty\frac{\|T(t)x\|}{t}\,dt\ \le\ M\|x\|\log t_0+\frac{C}{\varepsilon}(\log t_0)^{-\varepsilon}.			
		\end{equation}

	\end{enumerate}
\end{proposition}

\begin{proof}
	(1) Let $x\in\mathcal{S}.$ Take $t>1.$ For $t\leq s\le t^2$ we have $\|T(t^2)x\|=\|T(t^2-s)T(s)x\|\leq M\|T(s)x\|,$ so
	\begin{equation*}
\int_t^{t^2}\frac{\|T(s)x\|}{s}\,ds \geq  \frac{1}{M}\|T(t^2)x\|\int_t^{t^2}\frac{ds}{s}
=\frac{1}{M}\|T(t^2)x\|\log t.		
	\end{equation*}
	Taking $r=t^2,$ we have
	\begin{equation*}
		\|T(r)x\|\log r\leq 2M\int_{\sqrt{r}}^r \frac{\|T(s)x\|}{s}ds.
	\end{equation*}

	Let $\varepsilon>0.$ Since $x\in\mathcal{S}$, the function $s\mapsto\frac{\|T(s)x\|}{s}$ is integrable on $[1,\infty).$ Thus, there exists $R\geq 1$ such that
    \begin{equation*}
	\int_R^\infty\frac{\|T(s)x\|}{s}\,ds<\frac{\varepsilon}{2M}.
     \end{equation*}
	For every $r>R^2$ we have $\sqrt{r}>R$, hence $[\sqrt{r},r]\subset[R,\infty)$ and
	\begin{equation*}
		\|T(r)x\|\log{r} \leq 2M\int_{\sqrt r}^{r}\frac{\|T(s)x\|}{s}ds \leq 2M\int_{R}^{\infty}\frac{\|T(s)x\|}{s}ds<\varepsilon.	\end{equation*}
 Hence,
	\begin{equation*}
		\lim_{t\to\infty}\|T(t)x\|\log t=0.
	\end{equation*}

	(2) Split the integral at $t_0.$ On the interval $[1,t_0],$ we use the hypothesis $\|T(t)x\|\le M\|x\|$ to obtain	
	
	$$\int_1^{t_0}\frac{\|T(t)x\|}{t}\,dt\le M\|x\|\int_1^{t_0}\frac{dt}{t}=M\|x\|\log t_0 .$$
	
	Next, on $[t_0,\infty)$ we use the substition $v=\log t$ to obtain
	\begin{equation*}
\int_{t_0}^\infty\frac{\|T(t)x\|}{t}\,dt\le C\int_{t_0}^\infty\frac{(\log t)^{-1-\varepsilon}}{t}\,dt=C\int_{\log t_0}^{\infty}v^{-1-\varepsilon}\,dv=\frac{C}{\varepsilon}(\log t_0)^{-\varepsilon} .		
	\end{equation*}
	Adding the two bounds we obtain the estimate \eqref{Estimate1}, which implies also that $x\in\mathcal{S}.$

\end{proof}

\begin{remark}
	Proposition \ref{Prop2.2} shows that $x\in\mathcal{D}_{\log}(A)$ forces $\|T(t)x\|\log t\to 0,$ a condition on the orbit that no part of Definition \ref{Def1} guarantees. For semigroups that are not exponentially stable, $\mathcal{D}_{\log}(A)$ may therefore be small, and its density has to be verified case by case rather than assumed.
	
	
\end{remark}

\begin{theorem}\label{Th2.0}
If {\bf (H)} holds, then
	\begin{enumerate}
		\item $D(A)\subset \D_0=\D_{\log}(A),$ $\D_{\log}(A)$ is dense in $X,$ and invariant under the $C_0-$semigroup $\{T(t)\}_{t\geq 0}.$
		\item For each $x\in \D_{\log}(A),$ 
		\begin{equation*}
			L_Fx=\int_0^\infty \left(\frac{1}{1+\lambda}x-(\lambda+A)^{-1}x\right)d\lambda,
		\end{equation*} 
		the right-hand side converging absolutely.
		\item $A$ is nonnegative, $L_F$ is a closable operator (so that $A$ admits a Frullani logarithm), $D(\log_F(A))\subseteq D(\log_N(A))$ and $\log_N(A)x=\log_F(A)x$ for all $x\in D(\log_F(A)).$
	\end{enumerate}
\end{theorem}
\begin{proof}
	(1) By \textbf{(H)} we have $\int_1^\infty\|T(t)x\|\frac{dt}{t}\leq M\int_1^\infty e^{-\omega t}\frac{dt}{t}\|x\|\leq\frac{M}{\omega}e^{-\omega}\|x\|.$ Thus $\mathcal{S}=X$ and, by Proposition \ref{Prop2.0}, $\D_{\log}(A)=\D_0.$ By Proposition \ref{Prop2.1}, $D(A)\subseteq\D_0.$ As $-A$ generates $\{T(t)\}_{t\geq 0},$ the domain of $A$ is dense, and therefore $\D_{\log}(A)$ is dense in $X.$ The $T(t)$-invariance follows from
	Proposition \ref{Prop2.0}.
	
	(2) Since $\frac{1}{t}=\int_0^\infty e^{-\lambda t}d\lambda,$ by Tonelli's theorem we have
	\begin{equation*}
		\int_0^\infty\int_0^\infty e^{-\lambda t}\|e^{-t}x-T(t)x\|d\lambda dt
		=\int_0^\infty\frac{\|e^{-t}x-T(t)x\|}{t}dt<\infty,
	\end{equation*}
	for all $x\in\D_{\log}(A).$ Since $\omega_0(T)<0$ we have $\int_0^\infty e^{-\lambda t}T(t)x\,dt=(\lambda+A)^{-1}x$ for $\lambda>0,$ and as $\int_0^\infty e^{-\lambda t}e^{-t}x\,dt=\frac{1}{1+\lambda}x,$ we obtain by Fubini's theorem that
	\begin{equation*}
		L_Fx=\int_0^\infty \left(\frac{1}{1+\lambda}x-(\lambda+A)^{-1}x\right)d\lambda,
	\end{equation*} 
	for all $x\in \D_{\log}(A).$ Moreover, by Tonelli's theorem,
	\begin{equation}\label{EqAbsRes}
		\int_0^\infty\left\|\frac{1}{1+\lambda}x-(\lambda+A)^{-1}x\right\|d\lambda\leq \int_0^\infty\int_0^\infty e^{-\lambda t}\|e^{-t}x-T(t)x\|dt d\lambda=\int_0^\infty\frac{\|e^{-t}x-T(t)x\|}{t}dt<\infty,
	\end{equation}
	that is, the right-hand side converges absolutely.

	(3) By \textbf{(H)} and the Hille-Yosida theorem, $\{\lambda\in\C:{\rm Re}\lambda>-\omega\}\subseteq\rho(-A)$ and 
	\begin{equation*}
		\|(\lambda+A)^{-1}\|\leq\frac{M}{\lambda+\omega}\leq \frac{M'}{1+\lambda},\quad \lambda\geq 0,\quad\mbox{where}\quad M':=M\max\{1,\omega^{-1}\}.
	\end{equation*}
	In particular, $(-\infty,0]\subset\rho(A)$ and $A$ is a nonnegative operator. Moreover, $A$ is densely defined, and therefore $\log_N(A)$ is well defined.
	
	Now, let $x\in\D_{\log}(A).$ By (2) and \eqref{EqAbsRes}, the integral $\int_0^\infty \left(\frac{1}{1+\lambda}x-(\lambda+A)^{-1}x\right)d\lambda$ converges absolutely and equals $L_Fx.$ By Lemma \ref{Lemma10}, $x\in D(\log_N(A))$ and $\log_N(A)x=L_Fx.$ This means that
	\begin{equation*}
		L_F\subseteq \log_N(A).
	\end{equation*}
	Since $\log_N(A)$ is a closed operator, $L_F$ admits a closed extension and therefore $L_F$ is closable. As $\D_{\log}(A)$ is dense by (1), $A$ admits a Frullani logarithm, $\log_F(A)=\overline{L_F}$ and, since $\overline{L_F}$ is the smallest closed extension of $L_F,$ we conclude that $\log_F(A)\subseteq\log_N(A),$ that is, $D(\log_F(A))\subseteq D(\log_N(A))$ and $\log_N(A)x=\log_F(A)x$ for every $x\in D(\log_F(A)).$
\end{proof}

\begin{proposition}\label{Prop2.3}
		Assume {\bf (H)}.  Then, for every $x\in D(A),$ 
	\begin{equation}
	\log_F(A)x=\int_0^\infty 	\frac{e^{-t}x-T(t)x}{t}dt.
	\end{equation}
	Moreover,
	\begin{equation}\label{Eq2.4}
		\log_F(A)x=	\int_0^\infty
		\frac{(A-I)(\lambda I+A)^{-1}x}{1+\lambda}d\lambda,
		\qquad x\in D(A).
	\end{equation}
	Thus $\log_F(A)$ coincides with the corresponding Nollau logarithm on
	$D(A)$.
\end{proposition}

\begin{proof}
	The existence of the Frullani integral follows from Theorem \ref{Th2.0}. Now, set
	\begin{equation*}
		F_\lambda x:=\frac{(A-I)(\lambda I+A)^{-1}x}{1+\lambda}.		
	\end{equation*}
	Using $	A-I=(A+\lambda I)-(1+\lambda)I,$ we obtain
	\begin{equation}\label{Eq2-1}
		F_\lambda x
		=
		\frac{1}{1+\lambda}x-(\lambda I+A)^{-1}x.
	\end{equation}
	Since $-A$ generates an exponentially stable semigroup, the Laplace
	resolvent formula gives, for $\lambda\geq0$, $(\lambda I+A)^{-1}x=\int_0^\infty e^{-\lambda t}T(t)x\,dt.$ Also,
	\begin{equation*}
		\frac{1}{1+\lambda}x=\int_0^\infty e^{-(1+\lambda)t}xdt.		
	\end{equation*}
	Hence
	\begin{equation*}
		F_\lambda x
		=
		\int_0^\infty
		e^{-\lambda t}\big(e^{-t}x-T(t)x\big)\,dt.
	\end{equation*}
	By Theorem \ref{Th2.0}, we have
	\begin{equation*}
		\int_0^\infty\int_0^\infty
		e^{-\lambda t}
		\|e^{-t}x-T(t)x\|
		dtd\lambda=	\int_0^\infty
		\frac{\|e^{-t}x-T(t)x\|}{t}dt<\infty.
	\end{equation*}
	Thus Fubini's theorem applies, and
	
	\begin{equation*}
		\int_0^\infty F_\lambda xd\lambda=\int_0^\infty
		\int_0^\infty
		e^{-\lambda t}
		\left(e^{-t}x-T(t)x\right)
		dtd\lambda=
		\int_0^\infty
		\left(\int_0^\infty e^{-\lambda t}d\lambda\right)
		(e^{-t}x-T(t)x)dt=
		\int_0^\infty
		\frac{e^{-t}x-T(t)x}{t}dt.
	\end{equation*}
	
	This proves \eqref{Eq2.4} and concludes the proof.
\end{proof}

\begin{theorem}\label{Th2.2A}
	Assume {\bf (Hb)}. Then $\D_{\log}(A)=X,$ $L_F\in\mathcal{B}(X)$ and 
	\begin{equation}\label{Eq2.3}
		\log_F(A)
		=L_F=
		\frac{1}{2\pi i}
		\int_\Gamma
		\Log(\lambda)(\lambda I-A)^{-1}\,d\lambda=\Log(A),
	\end{equation}
	where $\Gamma\subset\C_+$ is a positively oriented cycle in $\C_+$ with with $n(\Gamma;z)=1$ for $z\in\sigma(A),$ $n(\Gamma;z)=0$ for $z\notin\C_+,$  and $\Log$ denotes the principal branch of the logarithm.
\end{theorem}
\begin{proof}
	Since $A$ is bounded operator and $\sigma(A)$ is a compact subset of $\C_+$,
	there exists a positively oriented cycle $\Gamma\subset\C_+$
	enclosing $\sigma(A).$

	 Let
	 \begin{equation*}
	 	\alpha:=\min_{\lambda\in\Gamma}{\rm Re}\lambda>0,
	 	\quad
	 	\Lambda:=\max_{\lambda\in\Gamma}|\lambda|,
	 	\quad
	 	C_\Gamma:=\max_{\lambda\in\Gamma}\|R(\lambda,A)\|. 
	 \end{equation*}
As $\Gamma$ is compact and $\lambda\mapsto R(\lambda,A)$ is continuous
on $\rho(A),$ all of them are finite and positive.

From $T(t)=e^{-tA}=\sum_{n=1}^\infty \frac{(-tA)^n}{n!}$ it follows that  $\|T(t)\|\leq e^{t\|A\|}.$ Thus $M_1:=\sup_{0\leq s\leq1}\|T(s)\|\leq e^{\|A\|}<\infty.$ Moreover, since $A$ is bounded, the spectral mapping theorem gives $\sigma(T(t))=e^{-t\sigma(A)},$ so $	\omega_0(T)=-\min\{{\rm Re}z: z\in\sigma(A)\}<0.$ Thus,  there exists $M\geq 1$, $\omega>0$ with $\|T(t)\|\leq Me^{-\omega t}$ for all $t\geq 0.$  
	
	Now, let $x\in X.$ For $0<t\leq 1,$ we have $\|e^{-t}x-T(t)x\|\leq t\|x\|+t\sup_{0\leq s\leq 1}\|T(s)\|\|A\|\|x\|,$ and for $t\geq 1,$ $\|e^{-t}x-T(t)x\|\leq (e^{-t}+Me^{-\omega t})\|x\|.$ Dividing by $t$ and integrating over $(0,\infty),$ we obtain that 
	\begin{equation*}
		\int_0^\infty\Bigl\lVert\frac{e^{-t}x-T(t)x}{t}\Bigr\rVert dt\ \le\ C_0\|x\|,
		\quad
		C_0:=1+M_1\|A\|+e^{-1}+\tfrac{M}{\omega}e^{-\omega},
	\end{equation*}
	for every $x\in X,$	that is $x\in \D_{\log}(A)$ for every $x\in X.$ We conclude that $\D_{\log}(A)=X.$ Moreover, the same inequality implies that $\|L_F\|\leq C_0.$ 
	
Now, write
	$\Phi(f):=\frac{1}{2\pi i}\int_\Gamma f(\lambda)R(\lambda,A)d\lambda.$ 
	Now, by the Riesz-Dunford calculus applied to $f\equiv 1$ and $f_t(\lambda)=e^{-\lambda t},$ we get
	\begin{equation}\label{Dunford}
		\frac{1}{2\pi i}\int_\Gamma R(\lambda,A)d\lambda=I,
		\quad\mbox{and}\quad \frac{1}{2\pi i}\int_\Gamma e^{-\lambda t}R(\lambda,A)d\lambda=e^{-tA}=T(t),
	\end{equation}
	where $T(t)=\sum_{n=0}^\infty \frac{(-tA)^n}{n!}.$

	On the other hand, the map
	$(t,\lambda)\mapsto\frac{e^{-t}-e^{-\lambda t}}{t}R(\lambda,A)x$ is continuous on
	$(0,\infty)\times\Gamma.$ 
	
	From the identity
	$e^{-t}-e^{-\lambda t}=\int_0^t(\lambda e^{-\lambda s}-e^{-s})ds$ it follows that
	$|e^{-t}-e^{-\lambda t}|\leq t(1+|\lambda|)$ for $0<t\leq 1,$ and
	$|e^{-t}-e^{-\lambda t}|\leq e^{-t}+e^{-\alpha t}$ for $t\geq 1.$ Hence
	\begin{equation*}
		\sup_{\lambda\in\Gamma}\int_0^\infty\frac{|e^{-t}-e^{-\lambda t}|}{t}dt\leq C_1:=(1+\Lambda)+e^{-1}+\frac{e^{-\alpha}}{\alpha}<\infty.
	\end{equation*}
	Therefore, 
	\begin{equation*}
		\int_\Gamma\int_0^\infty\frac{|e^{-t}-e^{-\lambda t}|}{t}\,\|R(\lambda,A)x\|dt |d\lambda|\leq C_1C_\Gamma\,\ell(\Gamma)\|x\|<\infty.
	\end{equation*}
   By Fubini's theorem 
   \begin{equation*}
	L_Fx=\int_0^\infty\frac{e^{-t}x-T(t)x}{t}dt
=\frac{1}{2\pi i}\int_\Gamma\left(\int_0^\infty\frac{e^{-t}-e^{-\lambda t}}{t}\,dt\right)R(\lambda,A)xd\lambda.   	
   \end{equation*}
   
   The scalar Frullani formula gives
   \begin{equation}\label{S-Frullani}
   	\Log z
   	=
   	\int_0^\infty
   	\frac{e^{-t}-e^{-tz}}{t}dt.
   \end{equation}
   Therefore,
   \begin{equation*}
   	L_F=\frac{1}{2\pi i}\int_\Gamma\Log(\lambda)R(\lambda,A)d\lambda.
   \end{equation*}
	
	As $\Log$ is holomorphic on $\C\setminus(-\infty,0]\supseteq\C_+\supseteq\sigma(A),$ the principal logarithm is holomorphic on a
	neighborhood of $\sigma(A)$, so the holomorphic functional calculus gives
	\begin{equation}\label{Log1}
		\Log(A)
		=\frac{1}{2\pi i}\int_\Gamma
		\Log(\lambda)(\lambda I-A)^{-1}d\lambda,
	\end{equation}
	that is, $\Phi(\Log)(A)=\Log(A).$
	
Finally, as $\D_{\log}(A)=X$ is dense, and $L_F$ is bounded (and therefore closable), we get $\log_F(A)=L_F.$

\end{proof}

\begin{proposition}\label{Prop2.4}
	Assume \textbf{(H)}. Then $-\logN(A)$ generates a $C_0$-semigroup on $X$, namely
	$\{A^{-s}\}_{s\geq 0}$, and
	\begin{equation*}
		\|A^{-s}\|\leq M\omega^{-s},\quad \mbox{for}\quad 0<s<1,\quad \mbox{and}\quad
		\|A^{-s}\|\le M\bigl(M/\omega\bigr)^{s}\quad\mbox{for}\quad s\geq 0.
	\end{equation*}
	Moreover, if $\omega>M,$ then this semigroup is exponentially stable with 
	\begin{equation*}
		\|A^{-s}\|\le M e^{-\nu s}\quad\mbox{for all}\quad s\geq 0,
	\end{equation*}
where $\nu:=\log(\omega/M)>0.$
\end{proposition}
\begin{proof}
	By the Hille-Yosida's theorem, $\|(t+A)^{-1}\|\le M/(t+\omega)$ for all $t\geq 0.$ On the other hand, Balakrishnan's formula gives,
	for $0<s<1$,
	\begin{equation*}
	A^{-s}=\frac{\sin\pi s}{\pi}\int_0^\infty t^{-s}(t+A)^{-1}dt,		
	\end{equation*}
	where this integral converges absolutely. Using
	$\int_0^\infty\frac{t^{-s}}{t+\omega}dt=\omega^{-s}\frac{\pi}{\sin\pi s},$ we get
	\begin{equation*}
		\|A^{-s}\|\le\frac{\sin\pi s}{\pi} M\omega^{-s}\frac{\pi}{\sin\pi s}=M\omega^{-s},\quad 0<s<1.
	\end{equation*}
	This implies that
	\begin{equation*}
 	\sup_{0<s<1}\|A^{-s}\|\leq M\sup_{0<s<1}\omega^{-s}= M\max\{1,\omega^{-1}\}<\infty,		
	\end{equation*}		
	since $s\mapsto\omega^{-s}$ is monotone on $[0,1].$ 
	
	Now, take $s\geq 0.$  Writing $s=n+r$ with $n\in\N_0,$ $0\leq r<1$,
	and using $\|A^{-1}\|\le M/\omega,$  $M^{r}\geq 1,$ we obtain
	\begin{equation*}
	\|A^{-s}\|\leq\left(\frac{M}{\omega}\right)^{n}M\omega^{-r}\leq M\left(\frac{M}{\omega}\right)^{n}M^{r}\omega^{-r}=M\left(\frac{M}{\omega}\right)^{s}, \quad s\geq 0.		
	\end{equation*}
	
	The semigroup law $A^{-s}A^{-r}=A^{-(s+r)}$ for $s,r\geq 0$ (with $A^{0}=I$) is standard, see \cite{Ko-66}. Hence, to prove that $\{A^{-s}\}_{s\geq 0}$ is strongly continuous, it suffices to prove the strong continuity at $s=0.$ Let $x\in D(A)$ and $0<s\leq\frac{1}{2}.$ Using $\frac{\sin\pi s}{\pi}\int_0^\infty\frac{t^{-s}}{1+t}dt=1$ and \eqref{EqNollauIntegrand}, we can write
\begin{equation*}
	A^{-s}x-x=\frac{\sin\pi s}{\pi}\int_0^\infty t^{-s}\left((t+A)^{-1}x-\frac{1}{1+t}x\right)dt=\frac{\sin\pi s}{\pi}\int_0^\infty t^{-s}\frac{(t+A)^{-1}(I-A)x}{1+t}dt.
\end{equation*}
Since $\|(t+A)^{-1}\|\leq M/(t+\omega),$ $t^{-s}\leq t^{-1/2}$ on $(0,1]$ and $t^{-s}\leq 1$ on $[1,\infty),$ we obtain
\begin{equation*}
	\|A^{-s}x-x\|\leq \frac{\sin\pi s}{\pi}M\|(I-A)x\|\left(\frac{1}{\omega}\int_0^1 t^{-1/2}dt+\int_1^\infty\frac{dt}{t^2}\right)=\frac{\sin\pi s}{\pi}M\|(I-A)x\|\left(\frac{2}{\omega}+1\right)\to 0,
\end{equation*}
as $s\to 0^+.$ Since $D(A)$ is dense in $X$ and $\sup_{0<s<1}\|A^{-s}\|<\infty,$ we obtain that $A^{-s}x\to x$ as $s\to 0^+$ for all $x\in X.$

Finally, if $B$ is the generator of $\{A^{-s}\}_{s\geq 0},$ then $B=-\logN(A),$ see \cite{No-69} and \cite{Ha-03}.

\end{proof}

\begin{corollary}\label{Corollary1}
	Assume \textbf{(H)}. Then
	\begin{equation*}
		\log_F(A)=\log_N(A),		
	\end{equation*}
	that is, $D(\log_F(A))=D(\log_N(A))$ and $\log_F(A)x=\log_N(A)x$ for every $x\in D(\log_F(A)).$ Moreover, for every $x\in D(\log_F(A))$ and $n\in\N,$ the vector
	\begin{equation*}
		x_n:=n(n+A)^{-1}x 		
	\end{equation*}
	belongs to $D(A)\subseteq\D_{\log}(A),$ so that the Frullani integral converges absolutely at $x_n,$
	and 
	\begin{equation}\label{EqApprox}
		x_n\to x,
		\qquad
		\log_F(A)x_n=\int_0^\infty\frac{e^{-t}x_n-T(t)x_n}{t}dt\to\log_F(A)x,
	\end{equation}
	as $n\to\infty.$ 
\end{corollary}

\begin{proof}
	Let $x\in D(\log_N(A))$ and $x_n:=n(n+A)^{-1}x$ for $n\in\N.$ As $x_n\in D(A)$, and $D(A)\subseteq\D_{\log}(A)$
	by Theorem \ref{Th2.0}, we obtain $x_n\in\D_{\log}(A)$ for all $n\in\N.$

	By the Hille-Yosida theorem,
	\begin{equation*}
		\|(n+A)^{-1}\|\leq\frac{M}{n+\omega},
		\quad\text{hence}\quad
		\sup_{n\in\N}\|n(n+A)^{-1}\|\leq M.		
	\end{equation*}
	For $y\in D(A)$ we have $n(n+A)^{-1}y-y=-(n+A)^{-1}Ay$, and therefore
	\begin{equation*}
		\|n(n+A)^{-1}y-y\|\le\frac{M}{n+\omega}\|Ay\|\to 0,\quad \mbox{as}\quad n\to\infty.
	\end{equation*}
	Uniform boundedness together with convergence on the dense subspace $D(A)$ implies that
	$n(n+A)^{-1}\to I$ strongly on $X.$ In particular $x_n\to x$.
	
	On the other hand, by Theorem \ref{Th2.0}, $L_Fx_n=\logN(A)x_n.$
	The bounded operator $n(n+A)^{-1}$ commutes with $(\lambda+A)^{-1}$ for all $\lambda\geq 0.$ Thus, by Lemma \ref{LemmaComm}, 
	$n(n+A)^{-1}D(\log_N(A))\subseteq D(\log_N(A))$ and $\log_N(A)n(n+A)^{-1}x=n(n+A)^{-1}\log_N(A)x$. Then
	\begin{equation*}
		L_Fx_n=\log_N(A)\,n(n+A)^{-1}x=n(n+A)^{-1}\logN(A)x\to\log_N(A)x.	
	\end{equation*}

	Using the above, we observe that $(x,\log_N(A)x)$ is the limit in $X\times X$ of the points
	$(x_n,L_Fx_n)\in{\rm Gr}(L_F).$ Thus,
	$(x,\logN(A)x)\in\overline{{\rm Gr}(L_F)}={\rm Gr}(\log_F(A)).$ That is,
	$x\in D(\logF(A))$ and $\logF(A)x=\logN(A)x$. This shows that $\log_N(A)\subseteq\log_F(A),$ and the reverse inclusion was proved in Theorem \ref{Th2.0}. Therefore $\log_F(A)=\log_N(A).$ 
	
	Finally, let $x\in D(\log_F(A))=D(\log_N(A)).$ Since $x_n\in\D_{\log}(A)$ and $\log_F(A)$ extends $L_F,$ we have $\log_F(A)x_n=L_Fx_n,$ and the convergences proved above give $x_n\to x$ and $\log_F(A)x_n\to\log_N(A)x=\log_F(A)x,$ which is \eqref{EqApprox}.
\end{proof}

\begin{corollary}\label{Corollary2}
	Assume \textbf{(H)} with $\omega>M.$ Then $\log_F(A)$ itself satisfies \textbf{(H)}. Thus
	$\log_F(\log_F(A))$ is defined, and
	\begin{equation*}
		\log_F(\log_F(A))x=\int_0^\infty \frac{e^{-t}x-A^{-t}x}{t}dt,\quad x\in \D_{\log}(\log_F(A)).
	\end{equation*}
\end{corollary}

\begin{proof}
	By Proposition \ref{Prop2.4}, $\|A^{-s}\|\leq M(M/\omega)^{s}$ with $M/\omega<1.$ By Corollary \ref{Corollary1}, $\log_F(A)=\log_N(A),$ and thus the
semigroup $\{A^{-s}\}_{s\geq 0}$ generated by $-\log_F(A)$ is exponentially stable. Applying Theorem \ref{Th2.0} to
$\log_F(A)$ we obtain the result.
\end{proof}

\section{Algebraic properties of $\log_F(A)$}\label{Sect3}

If $I$ denotes the identity operator in $X,$ then $-I$ is the generator of the $C_0$-semigroup $T(t)=e^{-tI}$ and from definition, it follows that
\begin{equation*}
	\log_F(I)x=0, \mbox{ for all } x\in X.
\end{equation*}

In the next result, for a given closed operator $A,$ we denote by $L_F^{(A)}$ to the integral given in Definition \ref{Def1}.

\begin{proposition}\label{Prop2.5}
	Let $-A$ generate $\{T(t)\}_{t\geq 0}$ and let $\mu>0.$ Then $-\mu A$ generates $T_\mu(t)=T(\mu t),$ 
	$\D_{\log}(\mu A)=\D_{\log}(A),$ and
	\begin{equation*}
    L_F^{(\mu A)}x=(\ln\mu)\,x+L_F^{(A)}x,\quad x\in\D_{\log}(A).		
	\end{equation*}
	In particular, under \textbf{(H)}, $\log_F(\mu A)=(\ln\mu)I+\log_F(A)$.
\end{proposition}
\begin{proof}
	Clearly $-\mu A$ generates $T_\mu(t)=T(\mu t)$ and 
	$\D_{\log}(\mu A)=\D_{\log}(A).$ Now, the substitution $s=\mu t$  gives
	$\int_0^\infty\frac{e^{-t}x-T(\mu t)x}{t}dt=\int_0^\infty\frac{e^{-s/\mu}x-T(s)x}{s}ds$, and the
	same substitution identifies the two domains. Since
	$\int_0^\infty\frac{|e^{-s/\mu}-e^{-s}|}{s}ds<\infty$ we can write
	\begin{equation*}
			L_F^{(\mu A)}x=\int_0^\infty\frac{e^{-s/\mu}x-e^{-s}x}{s}ds+\int_0^\infty\frac{e^{-s}x-T(s)x}{s}ds.
	\end{equation*}
	By \eqref{Eq2}, we get
		\begin{equation*}
		L_F^{(\mu A)}x=\int_0^\infty\frac{e^{-s/\mu}x-e^{-s}x}{s}ds+\int_0^\infty\frac{e^{-s}x-T(s)x}{s}ds=(\ln\mu)x+L_F^{(A)}x,
	\end{equation*}
	for all $x\in \D_{\log}(A).$ Now, if \textbf{(H)} holds, then $\log_F(\mu A)=(\ln\mu)I+\log_F(A)$ by Theorem \ref{Th2.0}.
	
\end{proof}

Proposition \ref{Prop2.5} can be extended to obtain, under suitable conditions on $A$ and $B,$ an explicit expression to $\log_F(AB)$ and $\log_F(AB^{-1}).$ We first consider the case where $A$ and $B$ are bounded operators satisfying {\bf (Hb)}.

The next result gives an important tool to obtain $\log_F(AB)$ for bounded operators $A$ and $B.$

\begin{lemma}\label{Lemma7}
	Let $A,B\in\mathcal{B}(X)$ with $AB=BA$. Let $\Gamma_1,\Gamma_2$ be positively oriented cycles surrounding
	$\sigma(A)$, $\sigma(B)$, enclosing regions $D_1,D_2$. For any $f$ holomorphic on a neighbourhood of
	$\overline{D_1}\times\overline{D_2}$ we define
	\begin{equation*}
	\Phi(f):=\frac{1}{(2\pi i)^2}\int_{\Gamma_1}\int_{\Gamma_2}f(z,w)\,R(z,A)R(w,B)dwdz .		
	\end{equation*}
	Then $\Phi$ is linear, $\|\Phi(f)\|\le C\sup_{\Gamma_1\times\Gamma_2}|f|$ with $C$
	independent of $f$, and
	\begin{equation*}
	\Phi(1)=I,\qquad \Phi(z)=A,\qquad \Phi(w)=B,\qquad \Phi(f)\Phi(g)=\Phi(fg).
	\end{equation*}
	If moreover $0\notin\overline{D_2}$, then $\Phi(w^{-1})=B^{-1}$.
\end{lemma}

\begin{proof}
	Since $A$ and $B$ commute, we get $	R(z,A)R(w,B)=R(w,B)R(z,A)$ for all $z\in\rho(A), w\in\rho(B).$ Moreover, clearly $\Phi$ is linear, and as the map
	$(z,w)\mapsto f(z,w)R(z,A)R(w,B)$ is continuous from the compact set
	$\Gamma_1^{*}\times\Gamma_2^{*}$ into $\mathcal{B}(X)$ we obtain
	\begin{equation*}
	\|\Phi(f)\|\leq\frac{\ell(\Gamma_1)\ell(\Gamma_2)}{(2\pi)^{2}}
	\max_{\Gamma_1}\|R(\cdot,A)\|\max_{\Gamma_2}\|R(\cdot,B)\|\sup_{\Gamma_1\times\Gamma_2}|f|=:C\sup_{\Gamma_1\times\Gamma_2}|f|.	
	\end{equation*}
 We observe that the independence of the choice of $\Gamma_1,\Gamma_2$ follows from Cauchy's theorem applied in each variable separately.

Now, consider $f(z,w)=f_1(z)f_2(w).$ As $R(\cdot,A)$ and $R(\cdot,B)$ commute, for such $f$ we get
\begin{equation}\label{EqLemma7}
\Phi(f_1f_2)=\left[\frac{1}{2\pi i}\int_{\Gamma_1}f_1(z)R(z,A)dz\right]
\left[\frac{1}{2\pi i}\int_{\Gamma_2}f_2(w)R(w,B)dw\right]=f_1(A)f_2(B).
\end{equation}
Now, as $A$ is a bounded operator, $\frac{1}{2\pi i}\int_{\Gamma_1}R(z,A)dz=I,$ thus, taking $(f_1,f_2)$ as $(1,1)$, $(z,1)$, and $(1,w)$ we get, respectively, $\Phi(1)=I,$ $\Phi(z)=A,$ $\Phi(w)=B.$ Additionally, if $0\notin\overline{D_2},$ then $w^{-1}$ is holomorphic and taking $f$ as $(1,w^{-1}),$ we obtain $\Phi(w^{-1})=B^{-1}.$ 

Finally, for multiplicativity property, let $f,g$ be holomorphic on an open set
$U\supseteq\overline{D_1}\times\overline{D_2}.$ Since $\overline{D_1}\times\overline{D_2}$ is
compact, we can find open sets $U_1\supseteq\overline{D_1},$
$U_2\supseteq\overline{D_2}$ with $U_1\times U_2\subseteq U.$ Choose cycles
$\Gamma_j'\subset U_j\setminus\overline{D_j}$ surrounding $\overline{D_j}$ with $\overline{D_j}\subset D_j', \overline{D_j'}\subset U_j$ for $j=1,2.$ Then $\Gamma_j$ and $\Gamma_j'$ are disjoint, and every $z\in\Gamma_1$ lies inside $\Gamma_1',$ and every $z'\in\Gamma_1'$ lies outside $\Gamma_1.$

Thus, $\Phi(g)$ may be computed over $\Gamma_1'$ and $\Gamma_2'.$ Using that $R(\cdot,A)$ and $R(\cdot,B)$ communte
\begin{multline*}
	\Phi(f)\Phi(g)=\frac{1}{(2\pi i)^4}\int_{\Gamma_1}\!\int_{\Gamma_2}\!\int_{\Gamma_1'}\!\int_{\Gamma_2'}
	f(z,w)\,g(z',w')\\[2pt]
	\times\,R(z,A)R(z',A)\,R(w,B)R(w',B)\,dw'\,dz'\,dw\,dz .
\end{multline*}
Since 
\begin{equation*}
	R(z,A)R(z',A)=\frac{R(z,A)-R(z',A)}{z'-z},
	\qquad
	R(w,B)R(w',B)=\frac{R(w,B)-R(w',B)}{w'-w},	
\end{equation*}
for $z\neq z'$ on $\Gamma_1\times\Gamma_1'$ and $w\neq w'$ on
$\Gamma_2\times\Gamma_2'.$ Thus, the term that have the resolvent operators of $A$ and $B$ in the last integral is
\begin{equation*}
	\frac{1}{(z'-z)(w'-w)}\Big[\underbrace{R(z,A)R(w,B)}_{\mathrm{(i)}}
	-\underbrace{R(z,A)R(w',B)}_{\mathrm{(ii)}}
	-\underbrace{R(z',A)R(w,B)}_{\mathrm{(iii)}}
	+\underbrace{R(z',A)R(w',B)}_{\mathrm{(iv)}}\Big].	
\end{equation*}

In $(iii)$ and $(iv),$ we integrate first in $z.$ As $z'\in\Gamma_1'$ lies outside $\Gamma_1$, the function
$z\mapsto f(z,w)/(z'-z)$ is holomorphic on a neighbourhood of $\overline{D_1}$, and thus, by Cauchy's theorem
$\int_{\Gamma_1}\frac{f(z,w)}{z'-z}dz=0.$ Similarly, in $(ii)$ we integrate first in $w.$ As $w'\in\Gamma_2'$ lies outside $\Gamma_2$, we get
$\int_{\Gamma_2}\frac{f(z,w)}{w'-w}dw=0.$  Thus, the integrals on $(ii), (iii)$ and $(iv)$ are equal to $0.$

To compute the integral over $(i),$ we first notice that in $(i)$ the resolvents do not depend on $z',w'.$ 
Moreover, as the whole integrand is continuous on the
compact set $\Gamma_1^{*}\times\Gamma_2^{*}\times\Gamma_1'^{*}\times\Gamma_2'^{*},$ and the
denominators being bounded below there by
$|z'-z|\ge{\rm dist}(\Gamma_1^{*},\Gamma_1'^{*})>0$ and
$|w'-w|\ge{\rm dist}(\Gamma_2^{*},\Gamma_2'^{*})>0$, we can use the Fubini's theorem to integrate the 
primed variables, to obtain
\begin{equation*}
	\frac{1}{(2\pi i)^{2}}\int_{\Gamma_1}\int_{\Gamma_2}f(z,w)\,G(z,w)\,R(z,A)R(w,B)\,dw\,dz,
	\quad
	G(z,w):=\frac{1}{(2\pi i)^{2}}\int_{\Gamma_1'}\int_{\Gamma_2'}\frac{g(z',w')\,dw'\,dz'}{(z'-z)(w'-w)}.
\end{equation*}
To evaluate $G$, we fix $z\in\Gamma_1$, $w\in\Gamma_2$ and integrate first in $w'.$ Since the function $w'\mapsto g(z',w')$ is holomorphic on $U_2$, and $n(\Gamma_2',w)=1$ because $w\in\Gamma_2\subset D_2',$ by Cauchy theorem we obtain
\begin{equation*}
	\frac{1}{2\pi i}\int_{\Gamma_2'}\frac{g(z',w')}{w'-w}dw'=n(\Gamma_2',w)g(z',w)=g(z',w).	
\end{equation*}
Similarly, as $z'\mapsto g(z',w)$ is holomorphic on $U_1,$ and $n(\Gamma_1',z)=1$ because $z\in\Gamma_1\subset D_1'$, we obtain
\begin{equation*}
	G(z,w)=\frac{1}{2\pi i}\int_{\Gamma_1'}\frac{g(z',w)}{z'-z}dz'=n(\Gamma_1',z)\,g(z,w)=g(z,w).
\end{equation*}
Substituting back, and noting that $fg$ is again holomorphic near
$\overline{D_1}\times\overline{D_2},$ we conclude that
\begin{equation*}
	\Phi(f)\Phi(g)=\frac{1}{(2\pi i)^{2}}\int_{\Gamma_1}\int_{\Gamma_2}f(z,w)g(z,w)R(z,A)R(w,B)dwdz
	=\Phi(fg).
\end{equation*}

\end{proof}

\begin{theorem}\label{Theorem3-Product}
	Let $A,B\in\mathcal{B}(X)$ with $AB=BA.$ Assume that
	\begin{equation*}
		\sigma(A)\subset S_{\theta_1},\qquad \sigma(B)\subset S_{\theta_2},\qquad
		\theta_1+\theta_2<\tfrac{\pi}{2}.
	\end{equation*}
	Then $A,$ $B,$ $AB,$ and $AB^{-1}$ satisfy {\bf (Hb)} and
	\begin{equation*}
		\log_F(AB)=\log_F(A)+\log_F(B),\quad\mbox{and}\quad \log_F(AB^{-1})=\log_F(A)-\log_F(B).
	\end{equation*}

\end{theorem}

\begin{proof}
	Choose $\theta_j'<\theta_j$ ($j=1,2$)  with $\sigma(A)\subset S_{\theta_1'}$, $\sigma(B)\subset S_{\theta_2'}$
	and cycles $\Gamma_1,\Gamma_2$ with $\overline{D_j}\subset S_{\theta_j'}.$ Then
	$\theta_1'+\theta_2'<\frac{\pi}{2}.$ This implies that $\overline{D_j}\subset\C_+$ and therefore, $A,B$ satisfy
	 {\bf (Hb)}. Let $\Phi$ be as in Lemma \ref{Lemma7}.
	
	Since $e^{-tzw}=\sum_{n=0}^\infty (-tzw)^n/n!$ converges uniformly on $\Gamma_1\times\Gamma_2$ (for each $t\geq 0$) and $\Phi$
	is a bounded and multiplicative function, we get $\Phi(e^{-tzw})=e^{-tAB}$. 
	
	Now, let $\alpha:=\min\{{\rm Re}(zw):z\in\Gamma_1,w\in\Gamma_2\}.$
	As $|\arg(zw)|\leq\theta_1'+\theta_2'<\frac{\pi}{2}$ and $zw\neq0$ there, we have $\alpha>0.$ Hence
	$\|e^{-tAB}\|\le Ce^{-\alpha t}$ and $AB$ satisfies {\bf (Hb)}.
	
	As in proof of Theorem \ref{Th2.2A}, we have	$\sup_{\Gamma_1\times\Gamma_2}\int_0^\infty\frac{|e^{-t}-e^{-tzw}|}{t}dt<\infty.$ Moreover, as $e^{-t}I=\Phi(e^{-t}\cdot 1)$ and ${\rm Re}(zw)>0$ the Frullani identity \eqref{Eq2} imply
	\begin{equation*}
		\log_F(AB)=\int_0^\infty\frac{e^{-t}I-e^{-tAB}}{t}dt=\Phi\left(\int_0^\infty\frac{e^{-t}-e^{-tzw}}{t}\,dt\right)=\Phi\bigl(\Log(zw)\bigr).
	\end{equation*}
	
   Now, for $(z,w)\in\overline{D_1}\times\overline{D_2}$ we have $|\arg z|+|\arg w|\le\theta_1'+\theta_2'<\tfrac\pi2<\pi$, so $\arg z+\arg w$ belongs to $(-\pi,\pi).$  Since the principal branch of logarithm is additive, we get
   \begin{equation*}
   \operatorname{Log}(zw)=\operatorname{Log}z+\operatorname{Log}w.   	
   \end{equation*}
Using the linearity of $\Phi$ and \eqref{EqLemma7} we obtain, by Theorem \ref{Th2.2A}, that
\begin{equation*}
	\Phi(\Log z)=\Phi_A(\Log)\Phi_B(1)=\Log(A)=\log_F(A),
\end{equation*}
where $\Phi_A,\Phi_B$ are the function $\Phi$ defined in Lemma \ref{Lemma7} for $A$ and $B.$ Similarly, $\Phi(\Log w)=\log_F(B).$ Therefore,
 $\log_F(AB)=\log_F(A)+\log_F(B).$

 Finally, replacing $zw$ by $zw^{-1}$, which is holomorphic on a neighbourhood of $\overline{D_1}\times\overline{D_2}$ because $0\notin\overline{D_2},$ we obtain $\Phi(zw^{-1})=\Phi_A(z)\Phi_B(w^{-1})=AB^{-1}.$ Since $|\arg(zw^{-1})|\le\theta_1'+\theta_2'<\frac{\pi}{2},$ we may proceed similarly (with $\alpha$ replaced by $\min\operatorname{Re}(zw^{-1})>0$) to obtain $\log_F(AB^{-1})=\log_F(A)-\log_F(B)$ using the well-known property  $\Log(zw^{-1})=\Log z-\Log w.$
\end{proof}

\begin{corollary}\label{Corollary4}
	Let $A\in\mathcal{B}(X)$ with $\sigma(A)\subset S_\theta$, and let $r\in\R\setminus\{0\}$ satisfy 
	\begin{equation*}
			\theta<\frac{\pi}{2}\quad\mbox{and}\quad |r|\theta<\frac{\pi}{2}.
	\end{equation*}
	Then $A$ and $A^{r}:=(z^{r})(A)$ both satisfy {\bf (Hb)}, with
	$\sigma(A^{r})\subset S_{|r|\theta}$, and 
	\begin{equation*}
			\log_F(A^{r})=r\log_F(A).
	\end{equation*}
	In particular $\log_F(A^{n})=n\log_F(A)$ for $n\in\N$ whenever $\sigma(A)\subset S_{\pi/2n}$, and
	$\log_F(A^{-1})=-\log_F(A)$ whenever $\sigma(A)\subset\C_+.$
\end{corollary}
\begin{proof}
	
	Since $\sigma(A)$ is compact in the open sector $S_\theta,$ we can take $\theta'$ with $\max_{z\in\sigma(A)}|\arg z|<\theta'<\theta,$ 	
	and a cycle $\Gamma$ admissible for $A$ with $\overline{D}\subset S_{\theta'}.$ As $z\mapsto z^{r}$ is holomorphic on $\mathbb{C}\setminus(-\infty,0]\supseteq\overline{D},$ we can define
	\begin{equation*}
		A^{r}:=(z^{r})(A)=\frac{1}{2\pi i}\int_\Gamma z^{r}R(z,A)dz,\quad z^{r}:=e^{r\Log z}.
	\end{equation*}	
	By the spectral mapping theorem $\sigma(A^{r})=\{z^{r}:z\in\sigma(A)\}.$ 
	For $z\in\sigma(A)$ we have $\arg(z^{r})=r\arg z$, hence $|\arg(z^{r})|\le|r|\theta'<|r|\theta<\tfrac{\pi}{2}.$ Thus	$\sigma(A^{r})\subset S_{|r|\theta'}\subset\mathbb{C}_+.$ Therefore, 	so $A^{r}$ is bounded with spectrum in the right half-plane. This means that {\bf (Hb)} holds, and by Theorem \ref{Th2.2A} we obtain $\log_F(A^{r})=\Log(A^{r}).$

	On the other hand, the composition rule for the functional calculus with $f(z)=z^r$ and $g(z)=\Log z,$ gives
	\begin{equation*}
		\Log(A^{r})=(\Log\circ z^{r})(A).
	\end{equation*}
	
	Finally, on $\overline{D}\subset S_{\theta'},$ $\Log(z^{r})=r\Log z$ for $|r\arg z|<\pi.$ But $|r\arg z|\le|r|\theta'<\tfrac\pi2<\pi$ and thus $(\Log\circ z^{r})(A)=(r\Log z)(A)=r\Log(A).$ Therefore, we conclude that 
	\begin{equation*}
	\log_F(A^{r})=\Log(A^{r})=r\Log(A)=r\log_F(A).
	\end{equation*}
\end{proof}

	
\begin{remark}\label{Remark2} 
We observe that for an unbounded operator $A$ satisfying {\bf (H)} the operator $A^{-1}$ is bounded, because $A^{-1}x=\int_0^\infty T(t)xdt.$ Now, if $0\in\rho(A{^{-1}})$ then $(A^{-1})^{-1}=A$ would be a bounded operator. Thus,  $0\in\sigma(A^{-1}),$ and therefore $A^{-1}$ fails {\bf (Hb)}. By Proposition \ref{Lemma6} (below) the Frullani integral for $A^{-1}$ does not converge absolutely on all of $X.$ This means that the quotient rule of Theorem \ref{Theorem3-Product} does not cover the operator $A^{-1}$ when $A$ is unbounded. Nevertheless, $A^{-1}$ may still admit a Frullani logarithm in the sense of Definition \ref{Def1}, with $\D_{\log}(A^{-1})$ a proper dense subspace of $X$; see Example \ref{ExDiag} for a closely related situation.
	\end{remark}

Let $0\leq \theta<\pi.$ We say that $A$ is a {\em sectorial operator} of angle $\theta$ if

\begin{equation*}
\sigma(A)\subseteq\overline{S_\theta}\quad\mbox{and}\quad M_{\theta'}:=\sup\bigl\{\|z(z-A)^{-1}\|\;:\;z\notin\overline{S_{\theta'}}\bigr\}<\infty\ \ \text{for every }\theta'\in(\theta,\pi).
\end{equation*}
For $\theta=0$, $\overline{S_0}:=[0,\infty)$.

Now, define
\begin{equation*}
\mathcal{H}(\theta):=\left\{A\,\,\mbox{is densely defined and sectorial of angle }\theta<\frac{\pi}{2}\ \mbox{with}\ 0\in\rho(A)\right\}.
\end{equation*}

\begin{lemma}\label{Lemma8}
	If $A\in\mathcal{H}(\theta)$, then $A$ satisfies {\bf (H)}, and $-A$ generates an exponentially
	stable analytic semigroup.
\end{lemma}

\begin{proof}
	Since $0\in\rho(A)$ and $\sigma(A)$ is a closed set, there exits $\delta>0$ with 
	$\sigma(A)\subseteq\overline{S_\theta}\setminus B(0,2\delta).$ For any $z$ in that set we have
	$|\arg z|\le\theta<\frac{\pi}{2}$ and $|z|\geq 2\delta.$ Thus
	\begin{equation*}
		{\rm Re} z=|z|\cos(\arg z)\ \ge\ |z|\cos\theta\ \ge\ 2\delta\cos\theta>0
	\end{equation*}
	
    Now, take $\theta'\in(\theta,\tfrac{\pi}{2})$ be fixed and
	let $\lambda\neq0$ satisfying $|\arg\lambda|<\pi-\theta'.$ For $z:=-\lambda$ we have
	$|\arg z|>\theta'$, so $z\notin\overline{S_{\theta'}}$ and therefore $z\in\rho(A),$ that is
	$\lambda\in\rho(-A)$. Since $(\lambda+A)^{-1}=-(z-A)^{-1}$ and $|\lambda|=|z|$,
	\begin{equation}\label{Eq3.1}
		\bigl\lVert\lambda(\lambda+A)^{-1}\bigr\rVert=\bigl\lVert z(z-A)^{-1}\bigr\rVert\le M_{\theta'} .
	\end{equation}
	This means that $\rho(-A)$ contains the sector $\{\lambda\neq0:|\arg\lambda|<\frac\pi2+\varepsilon\}$ with
	$\varepsilon:=\frac\pi2-\theta'>0$, and \eqref{Eq3.1} holds there. Since $A$ is densely defined, by 	\cite[Theorem 3.7.11]{Ar-Ba-Hi-Ne-11}, $-A$ generates a bounded analytic semigroup $T$ of angle
	$\varepsilon$, with
	\begin{equation*}
	T(t)=\frac{1}{2\pi i}\int_{\Gamma}e^{\lambda t}(\lambda+A)^{-1}d\lambda ,	
	\end{equation*}
	where $\Gamma$ is a complex path that connects $\infty e^{-i\gamma}$ with $\infty e^{i\gamma}$ for any
	$\gamma\in(\frac{\pi}{2},\pi-\theta').$ Write $M:=\sup_{t\geq 0}\|T(t)\|<\infty$. Differentiating the
	representation under the integral sign gives the standard analytic-semigroup estimate
	\cite[Theorem 3.7.19]{Ar-Ba-Hi-Ne-11}
	\begin{equation}\label{Eq3.3}
		\|AT(t)\|\le\frac{C}{t}\quad t>0.
	\end{equation}
	On the other hand, as $0\in\rho(A)$ and for $t>0$ the range of
	$T(t)$ lies in $D(A)$, we have $T(t)=A^{-1}\left(AT(t)\right)$ and, by \eqref{Eq3.3}, we obtain
	\begin{equation*}
	\|T(t)\|\leq\|A^{-1}\|,\quad\mbox{and}\quad\|AT(t)\|\leq\frac{C\|A^{-1}\|}{t}\ \to 0\quad \mbox{as} 
\quad t\to\infty.
	\end{equation*}
	
	Choose $t_0>0$ with $\|T(t_0)\|\le\frac{1}{2}.$ Given any  $t\geq 0,$ write $t=nt_0+r$ with $n\in\N_0$ and
	$0\leq r<t_0.$ By the semigroup law, we obtain,
	\begin{equation*}
	\|T(t)\|\leq\|T(t_0)\|^{n}\|T(r)\|\leq M2^{-n}\leq 2M2^{-t/t_0}=2Me^{-\omega t},
	\end{equation*}
	where $\omega:=\frac{\ln 2}{t_0}>0.$ Then, $A$ satisfies {\bf (H)}.
\end{proof}

From this Lemma we deduce that $\log_F(A)$ is defined for every $A\in\mathcal{H}(\theta)$, and it coincides with $\log_N(A)$ by
Corollary \ref{Corollary1}. Additionally, we observe that if $A\in\mathcal{H}(\theta)$ is a bounded operator, then
$\sigma(A)\subset S_\theta.$

The identity \eqref{LogIdentities} in Theorem \ref{Th3.1} below are not new as
statements about the classical logarithm. For resolvent-commuting invertible sectorial operators
$A,B$ and $AB$ sectorial, Clark \cite[Proposition 3.5]{Cl-09} proves
\begin{equation*}
	\overline{\log_N(A)+\log_N(B)}=\log_N(AB).
\end{equation*}
However, the results below show that, under the stated
conditions, every operator appearing is Frullani-representable, so the identity holds for $\log_F$
as defined by \eqref{LFrunalli} and not merely for the functional-calculus logarithm.

 The proof of Theorem \ref{Th3.1} relies on the following result, which extends Proposition \ref{Prop2.5} to complex scalars.
 
 \begin{lemma}\label{LemmaRot}
 	Let $A\in\mathcal{H}(\theta)$ and let $c\in\C\setminus\{0\}$ with $|\arg c|+\theta<\pi.$ Then $(-\infty,0]\subset\rho(cA)$ and, for every $y\in D(A),$
 	\begin{equation}\label{EqRot}
 		\int_0^\infty\left(\frac{1}{1+\lambda}y-(\lambda+cA)^{-1}y\right)d\lambda=\log_F(A)y+(\Log c)\,y,
 	\end{equation}
 	where the integral converges absolutely. Moreover, if $\theta'\in(\theta,\pi-|\arg c|),$ then
 	\begin{equation}\label{EqRotBound}
 		\left\|\frac{1}{1+\lambda}y-(\lambda+cA)^{-1}y\right\|\leq \frac{\|y\|+|c|M_{\theta'}\|Ay\|}{\lambda^2},\quad \lambda\geq 1.
 	\end{equation}
 \end{lemma}
 \begin{proof}
 	Write $\varphi:=\arg c\in(-\pi,\pi)$ and fix $\theta'\in(\theta,\pi-|\varphi|).$ Let
 	\begin{equation*}
 		\Sigma:=\{0\}\cup\{s\in\C\setminus\{0\}: \arg s \mbox{ lies between } 0 \mbox{ and } -\varphi\}
 	\end{equation*}
 	be the closed sector bounded by the rays $[0,\infty)$ and $e^{-i\varphi}[0,\infty).$ For $s\in\Sigma\setminus\{0\}$ we have $|\arg(-s)|=\pi-|\arg s|\geq\pi-|\varphi|>\theta',$ so $-s\notin\overline{S_{\theta'}}$ and therefore $-s\in\rho(A)$ with
 	\begin{equation}\label{EqRot1}
 		\|(s+A)^{-1}\|=\|(-s-A)^{-1}\|\leq\frac{M_{\theta'}}{|s|},\quad s\in\Sigma\setminus\{0\}.
 	\end{equation}
 	As $0\in\rho(A),$ we get $-\Sigma\subset\rho(A).$ In particular, for $\lambda\geq 0$ we have $\lambda c^{-1}\in\Sigma,$ hence $\lambda+cA=c(\lambda c^{-1}+A)$ is invertible and
 	\begin{equation}\label{EqRot2}
 		(\lambda+cA)^{-1}=c^{-1}(\lambda c^{-1}+A)^{-1},\quad \lambda\geq 0.
 	\end{equation}
 	Moreover, for $s\in\Sigma$ the number $cs$ is either $0$ or satisfies $|\arg(cs)|=|\varphi+\arg s|\leq|\varphi|<\pi,$ and the elementary inequality
 	\begin{equation}\label{EqRot3}
 		|1+z|\geq\kappa(1+|z|),\quad |\arg z|\leq|\varphi|,\quad\mbox{where}\quad\kappa:=\cos\left(\tfrac{|\varphi|}{2}\right)>0,
 	\end{equation}
 	shows that $1+cs\neq 0$ on $\Sigma.$ The inequality \eqref{EqRot3} follows from
 	$|1+z|^2-\kappa^2(1+|z|)^2\geq 1+|z|^2+2|z|\cos\varphi-\frac{1+\cos\varphi}{2}(1+|z|)^2=\frac{1-\cos\varphi}{2}(1-|z|)^2\geq 0.$
 	
 	Fix $y\in D(A)$ and define
 	\begin{equation*}
 		f(s):=\frac{c}{1+cs}\,y-(s+A)^{-1}y,\quad s\in\Sigma.
 	\end{equation*}
 	Then $f$ is continuous on $\Sigma$ and holomorphic in its interior. Using $(s+A)^{-1}y=\frac{1}{s}y-\frac{1}{s}(s+A)^{-1}Ay$ for $s\neq 0,$ we can write
 	\begin{equation*}
 		f(s)=-\frac{1}{s(1+cs)}\,y+\frac{1}{s}(s+A)^{-1}Ay,\quad s\in\Sigma\setminus\{0\},
 	\end{equation*}
 	and \eqref{EqRot1}, \eqref{EqRot3} give
 	\begin{equation}\label{EqRot4}
 		\|f(s)\|\leq\frac{\|y\|}{\kappa|c||s|^2}+\frac{M_{\theta'}\|Ay\|}{|s|^2},\quad s\in\Sigma\setminus\{0\}.
 	\end{equation}
 	Since $f$ is bounded on the compact set $\{s\in\Sigma:|s|\leq 1\},$ the estimate \eqref{EqRot4} shows that $f$ is absolutely integrable along both rays bounding $\Sigma.$
 	
 	By \eqref{EqRot2} and the change of variable $\lambda=cs,$ $s\in e^{-i\varphi}[0,\infty),$ we have
 	\begin{equation*}
 		\int_0^\infty\left(\frac{1}{1+\lambda}y-(\lambda+cA)^{-1}y\right)d\lambda=\int_{e^{-i\varphi}[0,\infty)}\left(\frac{c}{1+cs}y-(s+A)^{-1}y\right)ds=\int_{e^{-i\varphi}[0,\infty)}f(s)ds,
 	\end{equation*}
 	and the first integral converges absolutely. For $R>0,$ Cauchy's theorem applied to $f$ on the circular sector $\{s\in\Sigma:|s|\leq R\}$ shows that the integrals of $f$ over the segments $[0,R]$ and $e^{-i\varphi}[0,R]$ differ by the integral of $f$ over the arc $\{s\in\Sigma:|s|=R\},$ whose norm is bounded by $|\varphi|R\sup_{|s|=R}\|f(s)\|\to 0$ as $R\to\infty$ by \eqref{EqRot4}. Therefore
 	\begin{equation*}
 		\int_{e^{-i\varphi}[0,\infty)}f(s)ds=\int_0^\infty f(s)ds=\int_0^\infty\left(\frac{c}{1+cs}-\frac{1}{1+s}\right)ds\,y+\int_0^\infty\left(\frac{1}{1+s}y-(s+A)^{-1}y\right)ds,
 	\end{equation*}
 	where both integrals in the right-hand side converge absolutely, because $\frac{c}{1+cs}-\frac{1}{1+s}=\frac{c-1}{(1+cs)(1+s)}$ and by \eqref{EqRot3}. By Lemma \ref{Lemma8}, $A$ satisfies {\bf (H)}, and since $y\in D(A)\subseteq\D_{\log}(A),$ Theorem \ref{Th2.0} shows that the last integral is equal to $L_Fy=\log_F(A)y.$ Finally, as $1+cs\in\C\setminus(-\infty,0]$ for $s\geq 0,$ the function $s\mapsto\Log(1+cs)-\log(1+s)=\Log\left(\frac{1+cs}{1+s}\right)$ is a primitive of $\frac{c}{1+cs}-\frac{1}{1+s}$ on $[0,\infty),$ and thus
 	\begin{equation*}
 		\int_0^\infty\left(\frac{c}{1+cs}-\frac{1}{1+s}\right)ds=\lim_{s\to\infty}\Log\left(\frac{1+cs}{1+s}\right)=\Log c.
 	\end{equation*}
 	This proves \eqref{EqRot}. Finally, for $\lambda\geq 1,$ by \eqref{EqRot2} and \eqref{EqRot1} with $s=\lambda c^{-1},$
 	\begin{equation*}
 		\frac{1}{1+\lambda}y-(\lambda+cA)^{-1}y=-\frac{1}{\lambda(1+\lambda)}y+\frac{1}{\lambda}(\lambda c^{-1}+A)^{-1}Ay,\quad\mbox{and}\quad \|(\lambda c^{-1}+A)^{-1}\|\leq\frac{|c|M_{\theta'}}{\lambda},
 	\end{equation*}
 	which gives \eqref{EqRotBound}.
 \end{proof}

\begin{theorem}\label{Th3.1}
	Let $A\in\mathcal{H}(\theta_1)$, possibly unbounded, and let $B\in\mathcal{B}(X)$ be invertible with
	$\sigma(B)\subset S_{\theta_2}$. Assume that $A$ and $B$ commute in the resolvent sense, that is
	$(\lambda-A)^{-1}B=B(\lambda-A)^{-1}$ for $\lambda\in\rho(A)$, and that
	$\theta_1+\theta_2<\frac\pi2$. Then
	\[
	D(AB)=D(AB^{-1})=D(A),
	\]
	both $AB$ and $AB^{-1}$ lie in $\mathcal{H}(\theta_1+\theta_2)$, and 
	\begin{equation}\label{LogIdentities}
		\log_F(AB)=\log_F(A)+\log_F(B),
		\quad
		\log_F(AB^{-1})=\log_F(A)-\log_F(B),
	\end{equation}
	where $\log_F(B)\in\mathcal{B}(X)$. In particular, $D(\log_F(AB))=D(\log_F(AB^{-1}))=D(\log_F(A)).$
\end{theorem}

\begin{proof}
	We will define $\varepsilon:=\pm 1$ and we write $B^\varepsilon$ to denote $B$ or $B^{-1},$ and the two statements are proved together. 
	For $x\in D(A)$ write $x=(\lambda-A)^{-1}y.$ Then
	$Bx=(\lambda-A)^{-1}By\in D(A).$ Taking inverses and using the resolvent commutativity, we obtain similarly that 
	$B^{-1}x\in D(A).$ Hence $B^{\varepsilon}$ maps $D(A)$ onto $D(A),$ and thus
	$D(AB^{\varepsilon})=\{x:B^{\varepsilon}x\in D(A)\}=D(A).$ The closedness of $AB$ and $AB^{-1}$ follows from closedness of
	$A.$ In fact, if $x_n\to x$ and $AB^{\varepsilon}x_n\to y$, then $B^{\varepsilon}x_n\to B^{\varepsilon}x$,
	so $B^{\varepsilon}x\in D(A)$ and $AB^{\varepsilon}x=y$. Finally, 
	$(AB^{\varepsilon})^{-1}=B^{-\varepsilon}A^{-1}$ is bounded, so $0\in\rho(AB^{\varepsilon})$.

	Since $D(A)$ is dense, $AB^{\varepsilon}$ is densely defined. Now, we claim that $AB^{\varepsilon}$ is sectorial of angle $\le\theta_1+\theta_2$. In fact, as $\theta_1+\theta_2<\frac{\pi}{2},$ we can take $\theta_2'\in(\theta_2,\frac{\pi}{2}-\theta_1)$ such that $\sigma(B)\subset S_{\theta_2'}$ (recall that $\sigma(B)$ is a compact subset of the open sector $S_{\theta_2}$).	As $\theta_2'<\tfrac\pi2$, the sector $S_{\theta_2'}$ is convex, hence simply connected. 
	Then, (and similarly to the proof of Theorem \ref{Theorem3-Product}) we may choose a cycle $\Gamma_2$ admissible for $B$ whose enclosed region satisfies $\overline{D_2}\subset S_{\theta_2'}$. In particular $0\notin\overline{D_2}$, since $0\notin S_{\theta_2'}$ by the definition of a sector, so $w\mapsto w^{\pm1}$ and $\operatorname{Log}$ are holomorphic on a neighbourhood of $\overline{D_2}$, and $|\arg w^{\varepsilon}|<\theta_2'$ on $\overline{D_2}$.

	Let $\phi\in(\theta_1+\theta_2',\pi)$ be fixed and take $\theta_1'\in(\theta_1,\phi-\theta_2').$ 	For $\mu\neq 0$ with
	$|\arg\mu|\geq\phi$ define
	\begin{equation}\label{Eq3.4}
		R_\mu:=\frac{1}{2\pi i}\int_{\Gamma_2}w^{-\varepsilon}\bigl(\mu w^{-\varepsilon}-A\bigr)^{-1}R(w,B)\,dw .
	\end{equation}
	Then, $R_\mu$ is well defined. In fact, for any $w\in\overline{D_2}$ the principal argument of $\mu w^{-\varepsilon}$ satisfies 
	\begin{equation*}
		|\arg(\mu w^{-\varepsilon})|\geq \min\{|\arg\mu|-\theta_2',\ 2\pi-|\arg\mu|-\theta_2'\}\geq\min\{\phi-\theta_2',\pi-\theta_2'\}=\phi-\theta_2'>\theta_1',
	\end{equation*}
	which implies that $\mu w^{-\varepsilon}\notin\overline{S_{\theta_1'}}\supseteq\sigma(A).$ Since $A$ is a sectorial operator of angle $\theta_1<\theta_1'$, $\|\mu w^{-\varepsilon}\bigl(\mu w^{-\varepsilon}-A\bigr)^{-1}\|\le M_{\theta_1'},$ and therefore,
	\begin{equation*}
		\|w^{-\varepsilon}\bigl(\mu w^{-\varepsilon}-A\bigr)^{-1}\|\le\frac{M_{\theta_1'}}{|\mu|}.
	\end{equation*}
	Thus,
	\begin{equation}\label{Eq3.2}
		\|\mu R_\mu\|\ \le\ \frac{M_{\theta_1'}}{2\pi}\,\ell(\Gamma_2)\max_{\Gamma_2}\|R(\cdot,B)\| =:\ M',
	\end{equation}
	which is a bound independent of $\mu$ in the region $\{\mu\neq 0:|\arg\mu|\geq\phi\}.$
	
	It remains to prove that $R_\mu=(\mu-AB^{\varepsilon})^{-1}.$ In fact, define $G(w):=w^{-\varepsilon}(\mu w^{-\varepsilon}-A)^{-1}=w^{-\varepsilon}R(\mu w^{-\varepsilon},A)$ for $w$ in a neighbourhood of $\overline{D_2}.$ Then, $G(w)$ and $R(w,B)$ are bounded, and $G$ is holomorphic on a neighbourhood of $\overline{D_2}.$ Moreover, $G(w)$ commutes with $B,$ $B^{-1}$ and  with $R(w',B),$ for any $w'\in \Gamma_2.$ 
	
	From $AR(\mu w^{-\varepsilon},A)=\mu w^{-\varepsilon} R(\mu w^{-\varepsilon},A)-I,$ we obtain
	\begin{equation*}
		AG(w)=\mu w^{-2\varepsilon}R\left(\mu w^{-\varepsilon},A\right)-w^{-\varepsilon}I=:H(w).
	\end{equation*}
	Then $H$ is bounded and holomorphic near $\overline{D_2}$ because $0\not\in\overline{D}_2.$ 
	Therefore,
	\begin{equation*}
		\mu G(w)-w^{\varepsilon}H(w)=I.
	\end{equation*}
	
	We claim now that $R_\mu x\in D(AB^{\varepsilon})$ for all $x\in X.$ In fact, for any $x\in X,$ the functions $w\mapsto G(w)R(w,B)x$ and $w\mapsto H(w)R(w,B)x$ are continuous on the compact set $\Gamma_2^*.$ Since $A$ is closed and $AG(w)=H(w),$ we obtain $R_\mu x\in D(A)$ and $AR_\mu x=\frac{1}{2\pi i}\int_{\Gamma_2}H(w)R(w,B)xdw.$ Since $D(AB^{\varepsilon})=D(A),$ we obtain $R_\mu x\in D(AB^{\varepsilon}).$

	As $B^{\varepsilon}$ is bounded we have $AB^{\varepsilon}R_\mu x=B^{\varepsilon}AR_\mu x$, so
	\begin{equation*}
		(\mu-AB^{\varepsilon})R_\mu x
		=\frac{1}{2\pi i}\int_{\Gamma_2}\left[\mu G(w)-B^{\varepsilon}H(w)\right]R(w,B)xdw.
	\end{equation*}
	Since $\mu G(w)=I+w^{\varepsilon}H(w)$ and using that $H(w)$ commutes
	with $B^{\varepsilon}$, the integrand $\left[\mu G(w)-B^{\varepsilon}H(w)\right]R(w,B)x$ can be written as
	\begin{equation*}
		R(w,B)x+H(w)(w^{\varepsilon}I-B^{\varepsilon})R(w,B)x,\quad \mbox{for}\quad \varepsilon=\pm 1.
	\end{equation*}
	Since $\frac{1}{2\pi i}\int_{\Gamma_2}R(w,B)dw=I,$ the first term gives equal to $x.$ In the second term, for $\varepsilon=+1$ and $\varepsilon=-1,$ we obtain respectively
	\begin{equation*}
		(wI-B)R(w,B)=I,
		\quad
		(w^{-1}I-B^{-1})R(w,B)=-w^{-1}B^{-1}.
	\end{equation*}
	As $H$ is holomorphic near $\overline{D_2},$ we obtain that function $H(w)(w^{\varepsilon}I-B^{\varepsilon})R(w,B)$ is holomorphic on a
	neighbourhood of $\overline{D_2},$ so the integral of the second term is equal to $0$ by Cauchy's theorem. Hence
	$(\mu-AB^{\varepsilon})R_\mu x=x.$
	
	To prove that 
	$R_\mu(\mu-AB^{\varepsilon})=I$ on $D(A)$, let $x\in D(A).$ Since $R(w,B)$ commutes with
	the resolvent of $A$ it preserves $D(A),$ and thus  $z:=R(w,B)x\in D(A)$ and
	$G(w)Az=AG(w)z=H(w)z.$ Therefore
	\begin{equation*}
		G(w)(\mu-AB^{\varepsilon})z=\mu G(w)z-B^{\varepsilon}H(w)z.
	\end{equation*}
	Now, we may proceed similarly to the  previous paragraph to obtain that
	$R_\mu(\mu-AB^{\varepsilon})x=x.$
	
	Therefore, $\mu\in\rho(AB^{\varepsilon})$ and $R_\mu=(\mu-AB^{\varepsilon})^{-1}$ whenever $\mu\neq 0$ and $|\arg\mu|\geq\phi.$ Since $\phi\in(\theta_1+\theta_2',\pi)$ and $\theta_2'>\theta_2$ (close to $\theta_2$) are arbitrary, from \eqref{Eq3.2} we obtain that $\sigma(AB^{\varepsilon})\subseteq\overline{S_{\theta_1+\theta_2}}$ and that $AB^{\varepsilon}$ is sectorial of angle $\theta_1+\theta_2.$ As $AB^{\varepsilon}$ is densely defined and $0\in\rho(AB^{\varepsilon}),$ we conclude that
	$AB^{\varepsilon}\in\mathcal{H}(\theta_1+\theta_2).$ By Lemma \ref{Lemma8}, $AB^{\varepsilon}$ satisfies {\bf (H)}. Finally, by Corollary \ref{Corollary1}, $\log_F(AB^{\varepsilon})=\log_N(AB^{\varepsilon}).$

	Now, we prove the identities \eqref{LogIdentities}. Let $x\in D(A)=D(AB^{\varepsilon}).$ By Theorem \ref{Th2.0} applied to $AB^{\varepsilon},$
	\begin{equation}\label{Eq3.6}
		\log_F(AB^{\varepsilon})x=\int_0^\infty\left(\frac{1}{1+\lambda}x-(\lambda+AB^{\varepsilon})^{-1}x\right)d\lambda.
	\end{equation}
	Taking $\mu=-\lambda$ with $\lambda>0$ in
	\eqref{Eq3.4} (observe that $|\arg(-\lambda)|=\pi\geq\phi$) we get
	\begin{equation*}
		(\lambda+AB^{\varepsilon})^{-1}x=-R_{-\lambda}x=\frac{1}{2\pi i}\int_{\Gamma_2}w^{-\varepsilon}\left(\lambda w^{-\varepsilon}+A\right)^{-1}R(w,B)x\,dw=\frac{1}{2\pi i}\int_{\Gamma_2}\left(\lambda +w^{\varepsilon}A\right)^{-1}R(w,B)x\,dw,
	\end{equation*}
	and the same formula holds for $\lambda=0$ by continuity. For $w\in\Gamma_2$ write $y_w:=R(w,B)x.$ Since $R(w,B)$ commutes with the resolvent of $A,$ we have $y_w\in D(A)$ and $Ay_w=R(w,B)Ax.$ Inserting the identity $x=\frac{1}{2\pi i}\int_{\Gamma_2}R(w,B)xdw$ into \eqref{Eq3.6}, we obtain
	\begin{equation}\label{Eq3.7}
		\log_F(AB^{\varepsilon})x
		=\int_0^\infty\frac{1}{2\pi i}\int_{\Gamma_2}\left(\frac{1}{1+\lambda}y_w
		-(\lambda +w^{\varepsilon}A)^{-1}y_w\right)dw\,d\lambda.
	\end{equation}

	We claim that the integrand in \eqref{Eq3.7} is absolutely integrable over $(0,\infty)\times \Gamma_2.$ In fact, set $C_B:=\max_{\Gamma_2}\|R(\cdot,B)\|,$ so that $\|y_w\|\leq C_B\|x\|$ and $\|Ay_w\|\leq C_B\|Ax\|$ for all $w\in\Gamma_2.$ For $w\in\Gamma_2$ we have $|\arg w^{\varepsilon}|+\theta_1<\theta_2'+\theta_1<\frac{\pi}{2},$ and thus we may apply Lemma \ref{LemmaRot} with $c=w^{\varepsilon}$ and a fixed $\theta'\in(\theta_1,\pi-\theta_2').$ By \eqref{EqRotBound},
	\begin{equation*}
		\left\|\frac{1}{1+\lambda}y_w
		-(\lambda +w^{\varepsilon}A)^{-1}y_w\right\|\leq \frac{C_B\left(\|x\|+\max_{w\in\Gamma_2}|w|^{\varepsilon}M_{\theta'}\|Ax\|\right)}{\lambda^2},\quad \lambda\geq 1,\ w\in\Gamma_2.
	\end{equation*}
	On the other hand, the map $(\lambda,w)\mapsto(\lambda+w^{\varepsilon}A)^{-1}=w^{-\varepsilon}(\lambda w^{-\varepsilon}+A)^{-1}$ is continuous from the compact set $[0,1]\times\Gamma_2^*$ into $\mathcal{B}(X),$ because $-\lambda w^{-\varepsilon}\in\rho(A)$ for all such $(\lambda,w)$ (here we use $0\in\rho(A)$ for $\lambda=0$). Hence the integrand in \eqref{Eq3.7} is bounded on $[0,1]\times\Gamma_2^*,$ and the claim follows.
	
	By Fubini's theorem and \eqref{EqRot} in Lemma \ref{LemmaRot} (with $c=w^{\varepsilon}$ and $y=y_w$) we obtain
	\begin{align*}
		\log_F(AB^{\varepsilon})x
		&=\frac{1}{2\pi i}\int_{\Gamma_2}\left[\int_0^\infty\left(\frac{1}{1+\lambda}y_w
		-(\lambda +w^{\varepsilon}A)^{-1}y_w\right)d\lambda\right]dw\\
		&=\frac{1}{2\pi i}\int_{\Gamma_2}\left[\log_F(A)y_w+\Log(w^{\varepsilon})y_w\right]dw.
	\end{align*}
	Since $|\arg w|<\theta_2'<\frac{\pi}{2}$ on $\Gamma_2,$ we have $\Log(w^{\varepsilon})=\varepsilon\Log w.$ Moreover, as $y_w\in D(A)$ and $R(w,B)$ commutes with $(\lambda+A)^{-1}$ for all $\lambda\geq 0,$ Theorem \ref{Th2.0} gives
	\begin{equation*}
		\log_F(A)y_w=\int_0^\infty\left(\frac{1}{1+\lambda}R(w,B)x-(\lambda+A)^{-1}R(w,B)x\right)d\lambda=R(w,B)\log_F(A)x.
	\end{equation*}
	Since $\frac{1}{2\pi i}\int_{\Gamma_2}R(w,B)dw=I$ and, by
	Theorem \ref{Th2.2A}, $\frac{1}{2\pi i}\int_{\Gamma_2}\Log(w)R(w,B)dw=\Log(B)=\log_F(B),$ we obtain
	\begin{equation*}
		\log_F(AB^{\varepsilon})x=\log_F(A)x+\varepsilon\,\logF(B)x,\quad x\in D(A),\quad \mbox{for}\quad \varepsilon=\pm 1.
	\end{equation*}

		It remains to extend this identity from $D(A)$ to the domains of the logarithms. Let $x\in D(\log_F(A))$ and $x_n:=n(n+A)^{-1}x\in D(A).$ By Corollary \ref{Corollary1}, $x_n\to x$ and $\log_F(A)x_n\to\log_F(A)x.$ Since $\log_F(B)$ is bounded, 
	\begin{equation*}
		\log_F(AB^{\varepsilon})x_n=\log_F(A)x_n+\varepsilon\log_F(B)x_n\to\log_F(A)x+\varepsilon\log_F(B)x.
	\end{equation*}
	As $\log_F(AB^{\varepsilon})$ is closed, $x\in D(\log_F(AB^{\varepsilon}))$ and $\log_F(AB^{\varepsilon})x=\log_F(A)x+\varepsilon\log_F(B)x.$ 
	
	Conversely, let $x\in D(\log_F(AB^{\varepsilon})).$ Since $AB^{\varepsilon}$ satisfies {\bf (H)}, we may apply Corollary \ref{Corollary1} to $AB^{\varepsilon}$: the vectors $y_n:=n(n+AB^{\varepsilon})^{-1}x$ belong to $D(AB^{\varepsilon})=D(A),$ $y_n\to x$ and $\log_F(AB^{\varepsilon})y_n\to\log_F(AB^{\varepsilon})x.$ By the identity on $D(A),$
	\begin{equation*}
		\log_F(A)y_n=\log_F(AB^{\varepsilon})y_n-\varepsilon\log_F(B)y_n\to\log_F(AB^{\varepsilon})x-\varepsilon\log_F(B)x.
	\end{equation*}
	As $\log_F(A)$ is closed, $x\in D(\log_F(A))$ and $\log_F(A)x=\log_F(AB^{\varepsilon})x-\varepsilon\log_F(B)x.$ Therefore $D(\log_F(AB^{\varepsilon}))=D(\log_F(A))$ and \eqref{LogIdentities} holds.
\end{proof}

\begin{remark}
	We notice that if $A\in \mathcal{H}(\theta)$ is bounded, then $\sigma(A) \subset S_\theta.$ Thus, if $A\in \mathcal{H}(\theta)$ is bounded in  Theorem \ref{Th3.1}, then its proof gives an alternative proof of Theorem \ref{Theorem3-Product} without Lemma \ref{Lemma8}.
\end{remark}

	The power rule $\log_F(A^{r})=r\log_F(A)$ for an unbounded operator $A$ is not a consequence of Theorem \ref{Th3.1}, because $A^{r}$ is not of the form $AB$ with $B$ bounded, and the proof of Corollary \ref{Corollary4} relies on the Riesz-Dunford calculus for bounded operators. For $A\in\mathcal{H}(\theta)$ and $r>0$ with $r\theta<\frac{\pi}{2},$ such an identity has to be obtained instead from the corresponding properties of the fractional powers and the logarithm in the functional calculus for sectorial operators (see \cite{Ha-03, No-69}) combined with Lemma \ref{Lemma8} and Corollary \ref{Corollary1}. We do not pursue this here.


\section{On the logarithm of $T(t)$}\label{Sect4}

Formally $T(k)=e^{-kA}$ for all $k\in\N.$ So it is expected that $\log_F(T(k))=-kA.$ However, if we take $X=\mathbb{C},$ $A=1+2\pi i$ and $k=1,$ then $T(1)=e^{-1}$, $\log_F(T(1))=-1$, but $-kA=-1-2\pi i.$  In this section we will discuss about $\log_F(T(k))$ for any $k>0.$

\begin{lemma}\label{Lemma4}
	Let $A\in\mathcal{B}(X),$ $T(t)=e^{-tA}$ and let $k>0$ be fixed. For $\lambda\in\C$ define 
	\begin{equation*}
		E_\lambda:=\{z\in\C: e^{kz}=\lambda\}. 
	\end{equation*}
	Assume that $E_\lambda\cap \sigma(-A)=\emptyset.$ Then, $\lambda\in\rho(T(k))$ and
	
	\begin{equation*}
		(\lambda-T(k))^{-1}=\frac{1}{2\pi i}\int_{\Gamma} \frac{1}{\lambda-e^{k\omega}}(\omega+A)^{-1}d\omega,
	\end{equation*}
	where $\Gamma$ is any positively oriented cycle in $\C\setminus (E_{\lambda}\cup\sigma(-A))$ with $n(\Gamma;\cdot)=1$ on $\sigma(-A)$ and $n(\Gamma;\cdot)=0$ on $E_\lambda.$
\end{lemma}
\begin{proof}
	The set $E_\lambda$ is closed and discrete (it is empty if $\lambda=0$), so $U:=\C\setminus E_\lambda$ is an open set and, by the assumption, it contains the compact set $\sigma(-A).$ Thus, cycles $\Gamma$ as in the statement exist, and they are admissible for $-A$ and $U.$ The functions
	\begin{equation*}
		f(\omega):=\frac{1}{\lambda-e^{k\omega}},\qquad g(\omega):=\lambda-e^{k\omega},
	\end{equation*}
	are holomorphic on $U$ and $f(\omega)g(\omega)=1$ for all $\omega\in U.$ Since $(\omega+A)^{-1}=R(\omega,-A),$ the Riesz-Dunford calculus for the bounded operator $-A$ gives $g(-A)=\lambda-e^{-kA}=\lambda-T(k)$ and, by the multiplicativity of the calculus,
	\begin{equation*}
		f(-A)(\lambda-T(k))=(\lambda-T(k))f(-A)=(fg)(-A)=I.
	\end{equation*}
	Therefore, $\lambda\in\rho(T(k))$ and $(\lambda-T(k))^{-1}=f(-A)=\frac{1}{2\pi i}\int_{\Gamma}\frac{1}{\lambda-e^{k\omega}}(\omega+A)^{-1}d\omega.$
\end{proof}

\begin{proposition}\label{Prop3.1}
	Let $A\in\mathcal{B}(X)$ and $k>0.$ Assume
	\begin{equation*}
		\sigma(A)\subset\Sigma_k:=\left\{z\in\C:\ {\rm Re} z>0,\ |{\rm Im} z|<\frac{\pi}{2k}\right\}.
	\end{equation*}
	Then $T(k)$ satisfies {\bf (Hb)}, so that $\log(T(k))$ is defined by \eqref{LFrunalli} on all of
	$X$, and
	\begin{equation*}
			\log_F(T(k))=\log\left(T(k)\right)=-kA .
	\end{equation*}

\end{proposition}

\begin{proof}
	Take $B:=-A.$ Then $\sigma(B)$ is a compact subset of the open set
	$V:=\{z\in\mathbb{C}:{\rm Re}z<0, |{\rm Im}z|<\frac{\pi}{2k}\}.$

	Take
	\begin{equation*}
	a:=\max_{z\in\sigma(B)}{\rm Re} z<0,\quad b:=\min_{z\in\sigma(B)} {\rm Re} z,\quad	c:=\max_{z\in\sigma(B)}|{\rm Im} z|<\tfrac{\pi}{2k}.
	\end{equation*}
Now, choose $\varepsilon>0$ with $a+\varepsilon<0$ and $c+\varepsilon<\frac{\pi}{2k}.$ Define 
	\begin{equation*}
		K:=\left\{z:\ b-\varepsilon\leq {\rm Re}z\leq a+\varepsilon, |{\rm Im} z|\leq c+\varepsilon\right\},
		\quad\mbox{and}\quad 	\Gamma_1:=\partial K
	\end{equation*}
	with $\Gamma_1$ positively oriented. Thus $K$ is a closed rectangle, $\sigma(B)\subset {\rm Int}(K),$ $K\subset V$ is compact, $n(\Gamma_1;\cdot)=1$ on $\sigma(B)$ and $n(\Gamma_1;\cdot)=0$ off $K.$ That is, $K$ is the cycle $\Gamma_1$ together with the points it encloses.
	
	For $\omega\in K$ we have $|{\rm Im}(k\omega)|\leq k(c+\varepsilon)<\frac{\pi}{2}$, so
	${\rm Re} (e^{k\omega})=e^{k{\rm Re}\omega}\cos(k{\rm Im}\omega)>0$, and more precisely
	\begin{equation*}
	e^{kK}\subseteq\bigl\{w:\ e^{k(b-\varepsilon)}\leq|w|\leq e^{k(a+\varepsilon)},\
		|\arg w|\le k(c+\varepsilon)\bigr\}\subset\C_+.
	\end{equation*}
	 Let $\Gamma$ be the positively oriented boundary of the rectangle
	 \begin{equation*}
	 	\left\{w:  \frac{1}{2}e^{k(b-\varepsilon)}\cos\left(k(c+\varepsilon)\right)\leq{\rm Re} w\leq 2e^{k(a+\varepsilon)},
	 	\ |{\rm Im} w|\le 2e^{k(a+\varepsilon)}\right\},
	 \end{equation*}
	whose interior contains $e^{kK}$ and which lies in $\C_+$. By the spectral mapping theorem
	$\sigma(T(k))=e^{k\sigma(B)}\subset e^{kK}.$ This means that $\Gamma$ surrounds $\sigma(T(k))$ and the bounded operator $T(k)$ satisfies
	{\bf (Hb)}.
	
	Now, applying Theorem \ref{Th2.2A} to $T(k),$ for every $x\in X,$ we have
	\begin{equation*}
		\log_F(T(k))x=\log(T(k))x=\int_0^\infty\frac{e^{-s}x-e^{-sT(k)}x}{s}\,ds
		=\frac{1}{2\pi i}\int_\Gamma\Log(\lambda)(\lambda-T(k))^{-1}xd\lambda .	
	\end{equation*}
	
	Take a fixed $\lambda\in\Gamma.$ Since $e^{kK}$ lies in the interior of
	$\Gamma$ and $\lambda\in\Gamma$, no $\omega\in K$ satisfies $e^{k\omega}=\lambda.$ That is
	$E_\lambda\cap K=\emptyset$. In particular $E_\lambda\cap\sigma(B)=\emptyset$ and
	$n(\Gamma_1;\cdot)=0$ on $E_\lambda.$ So, by Lemma \ref{Lemma4}  we get
	\begin{equation*}
		(\lambda-T(k))^{-1}x=\frac{1}{2\pi i}\int_{\Gamma_1}\frac{(\omega+A)^{-1}x}{\lambda-e^{k\omega}}d\omega. 
	\end{equation*}
	Now, since cycles path are compact and the integrand
	$(\lambda,\omega)\mapsto\frac{\Log\lambda}{\lambda-e^{k\omega}}(\omega+A)^{-1}x$ is continuous on
	$\Gamma\times\Gamma_1,$ and we can use Fubini's theorem to obtain
	\begin{equation*}
		\log_F(T(k))x=\frac{1}{2\pi i}\int_{\Gamma_1}\left[\frac{1}{2\pi i}\int_\Gamma\frac{\Log\lambda}{\lambda-e^{k\omega}}\,d\lambda\right](\omega+A)^{-1}x d\omega .
	\end{equation*}
	
	On the other hand, for $\omega\in\Gamma_1$ the point $e^{k\omega}$
	belongs to the interior of $\Gamma,$ and $\Log$ is holomorphic on a neighbourhood of $\overline{\operatorname{int}\Gamma}\subset\C_+.$ As $|{\rm Im}(k\omega)|<\frac{\pi}{2}<\pi,$  $k\omega$ lies in the
	principal strip. Therefore
	\begin{equation*}
		\frac{1}{2\pi i}\int_\Gamma\frac{\Log\lambda}{\lambda-e^{k\omega}}\,d\lambda=\Log\bigl(e^{k\omega}\bigr)=k\omega.
	\end{equation*}

	Finally, by the Riesz-Dunford calculus applied to $f(\omega)=\omega,$ we get
	\begin{equation*}
		\log(T(k))x=\frac{k}{2\pi i}\int_{\Gamma_1}\omega\,(\omega-B)^{-1}x\,d\omega=kBx=-kAx . 	
	\end{equation*}
\end{proof}

\begin{lemma}\label{Lemma5}
	Let $B\in\mathcal{B}(X)$ and suppose that the improper integral
	\begin{equation*}
		\int_0^\infty\frac{e^{-s}x-e^{-sB}x}{s}ds:=\lim_{R\to\infty}\int_0^R\frac{e^{-s}x-e^{-sB}x}{s}ds
	\end{equation*}
	converges for every
	$x\in X.$ Then the resulting operator is bounded.
\end{lemma}
\begin{proof}
	
	Let $\psi(s):=\frac{e^{-s}I-e^{-sB}}{s}$ for $s>0$ and $\psi(0):=B-I.$ Then  $\psi$
	is norm-continuous on $[0,\infty).$ In fact, on the interval $(0,\infty)$ it is clear. For the norm-continuity at $s=0,$ we write 
	\begin{equation*}
		\psi(s)-(B-I)=\sum_{n=2}^\infty\frac{(-s)^{n-1}}{n!}\left(I-B^{n}\right).
	\end{equation*}
	Since  $s^{n-1}\leq s$ for $n\ge2$ and $0<s\leq 1$, $\sum_{n=2}^\infty \frac{1}{n!}=e-2<1$ and
	$\sum_{n=2}^\infty\frac{\|B\|^{n}}{n!}\le\|B\|^{2}e^{\|B\|},$ we get
	\begin{equation*}
		\|\psi(s)-(B-I)\|\leq s\sum_{n=2}^\infty\frac{1+\|B\|^{n}}{n!} \leq s\left(1+\|B\|^{2}e^{\|B\|}\right)\to 0,\quad \mbox{as}\quad s\to 0^+.
	\end{equation*}
	Therefore,  $\psi$ is bounded on compact subsets of $[0,\infty)$, so
	$L_R:=\int_0^R\psi(s)ds\in \mathcal{B}(X)$ for each $R>0.$ By hypothesis $\{L_Rx\}_{R>0}$ converges for every $x\in X$, so the family is pointwise bounded, and the uniform boundedness principle gives
	$C:=\sup_{R>0}\|L_R\|<\infty.$ Then, the strong limit $L$  satisfies
	$\|Lx\|=\lim_R\|L_Rx\|\le C\|x\|$, so $L\in \mathcal{B}(X).$

\end{proof}

For a bounded operator $B,$ the semigroup generated by $-B$ is $\{e^{-sB}\}_{s\geq 0}$ and we write $\D_{\log}(B)$ and $L_F^{(B)}$ for the domain and the operator of Definition \ref{Def1} associated to $B.$ We remark that Definition \ref{Def1} does not require $\D_{\log}(B)=X$: a bounded operator $B$ may admit a Frullani logarithm with $\D_{\log}(B)$ a proper dense subspace of $X,$ and in this case $\log_F(B)$ may be unbounded (see Example \ref{ExDiag} below). The next result characterizes the bounded operators whose Frullani integral converges absolutely on the whole space.

\begin{proposition}\label{Lemma6}
	Let $B\in\mathcal{B}(X).$ Then the following assertions are equivalent.
	\begin{enumerate}
		\item $\D_{\log}(B)=X,$ that is, $\int_0^\infty\frac{\|e^{-s}x-e^{-sB}x\|}{s}ds<\infty$ for every $x\in X.$
		\item $\sigma(B)\subset\C_+,$ that is, $B$ satisfies {\bf (Hb)}.
	\end{enumerate}
	In this case, $\log_F(B)=L_F^{(B)}=\Log(B)\in\mathcal{B}(X).$
\end{proposition}
\begin{proof}
	The implication $(2)\Rightarrow(1)$ and the last assertion are contained in Theorem \ref{Th2.2A}.
	
	Conversely, assume that $\D_{\log}(B)=X.$ By Proposition \ref{Prop2.0}, 
	\begin{equation*}
		\int_1^\infty\frac{\|e^{-sB}x\|}{s}ds<\infty\quad\mbox{for every}\quad x\in X.
	\end{equation*}
	Let $Y:=L^1\left([1,\infty),\frac{ds}{s};X\right)$ and define the linear operator $\Phi:X\to Y$ by $(\Phi x)(s):=e^{-sB}x.$ The operator $\Phi$ is closed: if $x_n\to x$ in $X$ and $\Phi x_n\to g$ in $Y,$ then a subsequence of $(\Phi x_n)$ converges to $g$ almost everywhere, while $(\Phi x_n)(s)=e^{-sB}x_n\to e^{-sB}x$ for every $s\geq 1,$ and thus $g=\Phi x.$ By the closed graph theorem, there exists a constant $C>0$ such that
	\begin{equation}\label{Eq4.0}
		\int_1^\infty\frac{\|e^{-sB}x\|}{s}ds\leq C\|x\|,\quad x\in X.
	\end{equation}
	
	Suppose that $\sigma(B)\not\subset\C_+.$ Since $\sigma(B)$ is compact and nonempty, we can take $\lambda\in\sigma(B)$ with ${\rm Re}\lambda=\min\{{\rm Re}z:z\in\sigma(B)\}\leq 0.$ Then $\lambda$ belongs to the boundary of $\sigma(B),$ and therefore $\lambda$ is an approximate eigenvalue of $B,$ that is, there exist $x_n\in X$ with $\|x_n\|=1$ and $\|(B-\lambda)x_n\|\to 0$ as $n\to\infty.$ For $s\geq 0$ and $x\in X,$
	\begin{equation*}
		e^{-s\lambda}x-e^{-sB}x=\int_0^s\frac{d}{dr}\left(e^{-(s-r)B}e^{-r\lambda}x\right)dr=\int_0^se^{-(s-r)B}e^{-r\lambda}(B-\lambda)x\,dr,
	\end{equation*}
	and thus $\|e^{-sB}x_n-e^{-s\lambda}x_n\|\leq s\,e^{s(\|B\|+|\lambda|)}\|(B-\lambda)x_n\|.$ Let $R>1$ be fixed. Since $|e^{-s\lambda}|=e^{-s{\rm Re}\lambda}\geq 1$ for $s\geq 0,$ we obtain, for $1\leq s\leq R,$
	\begin{equation*}
		\|e^{-sB}x_n\|\geq 1-R\,e^{R(\|B\|+|\lambda|)}\|(B-\lambda)x_n\|=:1-\delta_n,\quad\mbox{where}\quad \delta_n\to 0.
	\end{equation*}
	By \eqref{Eq4.0},
	\begin{equation*}
		C\geq\int_1^R\frac{\|e^{-sB}x_n\|}{s}ds\geq(1-\delta_n)\log R,
	\end{equation*}
	and letting $n\to\infty$ we get $\log R\leq C$ for every $R>1,$ which is a contradiction. Therefore, $\sigma(B)\subset\C_+.$
\end{proof}


\begin{lemma}\label{Lemma6}
	Let $B\in\mathcal{B}(X)$ with $0\in\sigma(B)$ or $\sigma(B)\cap\{{\rm Re} z<0\}\neq\emptyset.$ Then
	$\int_0^\infty\frac{e^{-s}x-e^{-sB}x}{s}ds$ diverges for some $x\in X$.
\end{lemma}
\begin{proof}
	
	For $R>0$ define $g_R(z):=\int_0^R\frac{e^{-s}-e^{-sz}}{s}\,ds$. Then $g_R$ is entire and $L_R=g_R(B),$ where 	$L_R:=\int_0^R\psi(s)ds$ and $\psi$ is the function given in the proof of Lemma \ref{Lemma5}. By the spectral mapping theorem for the
	holomorphic calculus,
	\begin{equation*}
		\|L_R\|\ \ge\ r\bigl(g_R(B)\bigr)=\max_{\lambda\in\sigma(B)}\|g_R(\lambda)\|.
	\end{equation*}
	Thus, it suffices to find a  $\lambda\in\sigma(B)$ with $|g_R(\lambda)|\to\infty.$ 
		
	\emph{Case 1: $0\in\sigma(B)$.} Take $\lambda=0.$ Then, $g_R(0)$ can be written as
	\begin{equation*}
	g_R(0)=\int_0^1\frac{e^{-s}-1}{s}\,ds+\int_1^R\frac{e^{-s}}{s}\,ds-\int_1^R\frac{ds}{s} . 
	\end{equation*}
	Since $|e^{-s}-1|\leq s$ for $s\in[0,1],$ the first term has modulus $\leq 1.$ The second is bounded by $e^{-1}$ and since $\int_1^R\frac{e^{-s}}{s}ds\le\int_1^\infty e^{-s}ds<\infty,$
	the third integral is equal to $\log R.$ Hence $g_R(0)\le 1+e^{-1}-\log R.$ Thus,
	\begin{equation*}
	|g_R(0)| \geq \log R-2,
	\end{equation*}
	for all $R\ge e^{2}.$ Therefore, 
	 $|g_R(0)|\to\infty$.
	
	\emph{Case 2: $\sigma(B)\cap\{{\rm Re} z<0\}\neq\emptyset.$} Take ${\rm Re}\lambda=-a<0$ for some $\lambda\in\sigma(B)$. We can write
	\begin{equation*}
	g_R(\lambda)=\int_0^1\frac{e^{-s}-e^{-s\lambda}}{s}ds+\int_1^R\frac{e^{-s}}{s}ds-\int_1^R\frac{e^{-s\lambda}}{s}ds.
	\end{equation*}
	From
	$e^{-s}-e^{-s\lambda}=\int_0^s(\lambda e^{-\sigma\lambda}-e^{-\sigma})d\sigma$ and
	$|e^{-\sigma\lambda}|=e^{a\sigma}\le e^{a}$ on $[0,1]$ it follows that
	$|e^{-s}-e^{-s\lambda}|\le s(1+|\lambda|e^{a}).$ Hence
	$\left|\int_0^1\frac{e^{-s}-e^{-s\lambda}}{s}ds\right|\le 1+|\lambda|e^{a}.$
	Moreover, $0\leq \int_1^R\frac{e^{-s}}{s}ds\leq e^{-1}.$ 	So it suffices to show that
	$|I_R|\to\infty,$ where $I_R:=\int_1^R\frac{e^{-s}}{s}ds.$

	In fact, integrating by parts with $u=1/s$ and $dv=e^{-s\lambda}ds,$ we obtain
	\begin{equation*}
		I_R=\frac{e^{-\lambda}}{\lambda}-\frac{e^{-R\lambda}}{\lambda R}
		-\frac{1}{\lambda}\int_1^R\frac{e^{-s\lambda}}{s^{2}}\,ds .
	\end{equation*}
	The first term has modulus $e^{a}/|\lambda|$ which is independent of $R.$ The second has modulus $e^{aR}/(|\lambda|R).$ Finally, in the third integral, we split it at $R/2$ and we use that $s^{-2}\leq 1$ on $[1,R/2]$ and
	$s^{-2}\le 4/R^{2}$ on $[R/2,R]$ to obtain
	\begin{equation*}
	\int_1^{R}\frac{e^{as}}{s^{2}}ds
		\leq\int_1^{R/2}e^{as}ds+\frac{4}{R^{2}}\int_{R/2}^{R}e^{as}ds
		\leq\frac{e^{aR/2}}{a}+\frac{4\,e^{aR}}{a\,R^{2}}.
	\end{equation*}
Therefore,
	\begin{equation*}
	|I_R| \geq \frac{e^{aR}}{|\lambda|R}\left(1-\frac{4}{aR}\right)
		-\frac{e^{a}}{|\lambda|}-\frac{e^{aR/2}}{a|\lambda|}.
	\end{equation*}
	To find a upper bound of $|I_R|,$ we will use the bound for the exponential function $e^{x}\geq \frac{x^2}{2}$ which is valid for all $x\geq 0.$ In fact, for $R\geq \frac{8}{a},$ we have $\left(1-\frac{4}{aR}\right)\geq\frac{1}{2}.$ Additionally, for $R>\frac{16e^a}{a^2}$ we have
	$\frac{a^2 R^2}{2}\geq 8
	Re^a.$ Using the bound for the exponential function, we get $e^{aR}\geq \frac{a^2R^2}{2}\geq 8Re^a.$ This inequality implies that
	$\frac{e^a}{|\lambda|}\leq \frac{e^{aR}}{8|\lambda|R}.$ Finally, for $R\geq \frac{64}{a^3},$ we have
	$\frac{a^3R^2}{8}\geq 8R.$ Using again the inequality for the exponential function, we have $e^{a\frac{R}{2}}\geq \frac{a^2R^2}{8}\geq \frac{8R}{a}.$ Multiplying this last inequality by $e^{\frac{aR}{2}}$ we get $e^{aR}\geq \frac{8Re^{\frac{aR}{2}}}{a}.$ This implies that
	$\frac{e^{\frac{aR}{2}}}{a|\lambda|}\leq \frac{e^{aR}}{8|\lambda|R}.$
		Now, take
	\begin{equation*}
		R_0:=\max\left\{\frac{8}{a},\ \frac{16e^{a}}{a^{2}},\ \frac{64}{a^{3}}\right\}.
	\end{equation*}
	Then, for any $R\geq R_0$ we have
\begin{equation*}
	|I_R|\geq \frac{e^{aR}}{R|\lambda|}\left(\frac{1}{2}-\frac{1}{8}-\frac{1}{8}\right)=\frac{e^{aR}}{4|\lambda|R}\to \infty,
\end{equation*}
because $\frac{e^{aR}}{R}\to\infty$ as $R\to\infty.$ Therefore, $|g_R(\lambda)|\to\infty.$

We conclude that, in both cases, $|g_R(\lambda)|\to\infty$ as $R\to\infty.$ This implies that $\sup_{R>0}\|L_R\|=\infty.$ But, by the proof of Lemma \ref{Lemma5}, each $L_R\in\mathcal{B}(X),$ and therefore, we can find an $x\in X$ such that $\sup_{R>0}\|L_Rx\|=\infty.$ For such $x$ the improper integral diverges, because a convergent family $\{L_Rx\}_{R>0}$ would be bounded for large $R,$ and $\{L_Rx\}_{0<R\leq R_0}$ is bounded for every $R_0>0.$

\end{proof}

\begin{theorem}\label{Th4.1}
	Assume {\bf (H)} and let $k>0.$ Then the following assertions are equivalent.
	\begin{enumerate}
		\item The Frullani integral of $T(k)$ converges absolutely for every $x\in X,$ that is, $\D_{\log}(T(k))=X,$ and
		\begin{equation*}
			\log_F(T(k))=-kA.
		\end{equation*}
		\item $A\in\mathcal{B}(X)$ and $\sigma(A)\subset\Sigma_k.$
	\end{enumerate}
\end{theorem}

\begin{proof}
	By Proposition \ref{Prop3.1} it follows that if $A\in\mathcal{B}(X)$ and $\sigma(A)\subset \Sigma_k$ then $T(k)$ satisfies {\bf (Hb)}, so that $\D_{\log}(T(k))=X$ by Theorem \ref{Th2.2A}, and $\log_F(T(k))=-kA.$
	
	Conversely, assume $(1).$ Since $\D_{\log}(T(k))=X,$ Proposition \ref{Lemma6} applied to $B=T(k)$ gives 
	$\sigma(T(k))\subset\C_+$ and
	$\logF(T(k))=\Log(T(k))\in\mathcal{B}(X).$ Hence $-kA=\log_F(T(k))$ is an everywhere defined bounded operator, that is, $A\in\mathcal{B}(X).$ 
	Take $g(\mu):=e^{-k\mu}.$ By the holomorphic calculus for the bounded operator $A,$ we have
	$T(k)=g(A),$  and by the spectral mapping theorem,
	$\sigma(T(k))=g(\sigma(A))\subset \C_+.$ 
	
	As $0\notin g(\sigma(A))$ and the $\Log$ function is holomorphic on a neighbourhood of it, we can apply the composition rule for the holomorphic calculus to obtain
	\begin{equation*}
		\Log\bigl(g(A)\bigr)=(\Log\circ g)(A).
	\end{equation*}
	Since $\Log(T(k))=-kA,$ we obtain that $h(A)=0,$ where the function $h$ is defined by $h(\mu):=\Log\bigl(e^{-k\mu}\bigr)+k\mu,$ which is holomorphic on the open set $\{\mu: e^{-k\mu}\notin(-\infty,0]\}\supseteq\sigma(A).$
	
	By spectral mapping applied to $h,$ we get $h(\sigma(A))=\sigma(h(A))=\sigma(0)=\{0\},
	$
	which implies that $\Log(e^{-k\mu})=-k\mu$ for every $\mu\in\sigma(A).$

	Fix $\mu\in\sigma(A)$ and write $k\mu=a+ib$ with
	$a,b\in\R.$ Since $k>0,$ conclusions about $a$ and $b$ transfer to ${\rm Re}\mu$ and ${\rm Im}\mu$ on
	dividing by $k.$

	Writing $\Log w=\log|w|+i\arg w$ with $\arg$ the \emph{principal} argument, valued in
	$(-\pi,\pi]$, and taking real parts in $\Log(e^{-a}e^{-ib})=-a-ib$ we obtain
	$\log e^{-a}=-a$, and taking the imaginary parts gives
	$\arg(e^{-k\mu})=-b$ with $\arg$ the principal argument, valued in $(-\pi,\pi].$ Thus
	\begin{equation}\label{Eq4.1a}
		|b|\leq\pi .
	\end{equation}

	As $\sigma(T(k))\subset\C_+,$ we obtain ${\rm Re}(e^{-k\mu})>0,$ that is $e^{-a}\cos b>0,$ hence $\cos b>0$ and
	\begin{equation}\label{Eq4.1b}
		b\in\left(-\frac{\pi}{2},\frac{\pi}{2}\right)+2\pi\Z .
	\end{equation}
	The only branch of \eqref{Eq4.1b} meeting $[-\pi,\pi]$ is the one centred at $0$, so
	intersecting with \eqref{Eq4.1a} yields $|b|<\frac{\pi}{2},$ that is
	$|{\rm Im}\mu|<\frac{\pi}{2k}.$
	
	Now, by {\bf (H)} we
	have $\|T(t)\|\le Me^{-\omega t}$ with $\omega>0$, so $\omega_0(T)\le-\omega$ and
	$s(-A)\le\omega_0(T)$ give
	\[
	\sigma(-A)\subseteq\{{\rm Re} z\le-\omega\},
	\qquad\text{i.e.}\qquad
	\sigma(A)\subseteq\{{\rm Re} z\ge\omega\}\subset\C_+.
	\]
	Thus $a=k{\rm Re}\mu\ge k\omega>0.$ Therefore,
	$\sigma(A)\subset\Sigma_k$.
\end{proof}

Theorem \ref{Th4.1} requires the Frullani integral of $T(k)$ to converge on the whole space $X.$ If this requirement is dropped, and $\log_F(T(k))$ is understood in the sense of Definition \ref{Def1}, then the identity $\log_F(T(k))=-kA$ may hold for unbounded operators $A,$ as the next example shows.

\begin{example}\label{ExDiag}
	Let $X=\ell^2(\N)$ and $Ae_n=a_ne_n$ with $a_n\geq 1$ real and $a_n\to\infty,$ with its maximal domain $D(A)=\{x\in\ell^2(\N): \sum_{n=1}^\infty a_n^2|x_n|^2<\infty\}.$ Then $A$ is unbounded, $-A$ generates the $C_0$-semigroup $T(t)e_n=e^{-ta_n}e_n$ and $\|T(t)\|\leq e^{-t},$ so that {\bf (H)} holds with $M=\omega=1.$ 
	
	Let $k>0$ be fixed and let $B:=T(k)\in\mathcal{B}(X),$ that is, $Be_n=b_ne_n$ with $b_n:=e^{-ka_n}\in(0,1).$ The semigroup generated by $-B$ is given by $e^{-sB}e_n=e^{-sb_n}e_n.$ Since $b_n\to 0,$ we have $0\in\sigma(B),$ and by Proposition \ref{Lemma6}, $\D_{\log}(B)\neq X.$ However, $T(k)$ admits a Frullani logarithm and 
	\begin{equation*}
		\log_F(T(k))=-kA.
	\end{equation*}
	In fact, for each $n\in\N$ we have $\int_0^\infty\frac{|e^{-s}-e^{-sb_n}|}{s}ds<\infty$ because $b_n>0.$ Hence $e_n\in\D_{\log}(B)$ for all $n\in \N,$ and therefore $\D_{\log}(B)$ contains the subspace $c_{00}$ of finitely supported sequences, which is dense in $X.$ Now, let $x=\sum_{n=1}^\infty x_ne_n\in\D_{\log}(B).$ As the coordinate functionals are bounded, they commute with the Bochner integral, and by \eqref{Eq2} we get
	\begin{equation*}
		\langle L_F^{(B)}x,e_n\rangle=\int_0^\infty\frac{e^{-s}-e^{-sb_n}}{s}ds\,x_n=\log(b_n)x_n=-ka_nx_n,\quad n\in\N.
	\end{equation*}
	Since $L_F^{(B)}x\in\ell^2(\N),$ this implies that $x\in D(A)$ and $L_F^{(B)}x=-kAx.$ Thus $L_F^{(B)}\subseteq -kA.$ As $-kA$ is closed, $L_F^{(B)}$ is closable and $\log_F(B)=\overline{L_F^{(B)}}\subseteq -kA.$ Conversely, let $x\in D(A)$ and let $P_mx:=\sum_{n=1}^m x_ne_n\in c_{00}\subseteq\D_{\log}(B).$ Then $P_mx\to x$ and $L_F^{(B)}P_mx=-kAP_mx=-kP_mAx\to -kAx$ as $m\to\infty,$ which shows that $x\in D(\log_F(B))$ and $\log_F(B)x=-kAx.$ Therefore $\log_F(T(k))=-kA,$ although $A$ is unbounded.
	
	The same argument shows that the bounded operator $A^{-1}$ (see Remark \ref{Remark2}) admits a Frullani logarithm and $\log_F(A^{-1})=-\log_F(A),$ where $\log_F(A)$ is the diagonal operator $e_n\mapsto\log(a_n)e_n$ with its maximal domain.
\end{example}

A characterization of the generators for which $\log_F(T(k))=-kA$ holds in the sense of Definition \ref{Def1} is not addressed here. The next example shows that this identity may also fail in a strong way.

\begin{example}
	Let $X=L^2[0,1]$ and let $\{T(t)\}_{t\geq 0}$ be the left-translation semigroup,
	\begin{equation*}
		(T(t)f)(x)=\begin{cases} f(x+t), & 0\le x\leq 1-t,\\[2pt] 0, & 1-t<x\le 1.\end{cases}
	\end{equation*}
	Extending $f$ by zero outside $[0,1]$ and writing $\tilde f$ for that extension, we have $(T(t)f)(x)=\tilde f(x+t)$ for $x\in[0,1].$ 	Then, $T(t)$ is a contraction semigroup
	\begin{equation*}
		\|T(t)f\|_{L^2}^2=\int_0^{1-t}|f(x+t)|^2dx=\int_t^{1}|f(y)|^2dy\le\|f\|^2.
	\end{equation*}

	Its generator is $-A$ with $Af=-f',$ and
	$D(A)=\{f\in H^1[0,1]:f(1)=0\}.$ Additionally, for any $\lambda\in\C,$ the equation $(\lambda+A)f=g,$ that is, $\lambda f-f'=g$ with $f(1)=0$, has the unique solution
	\begin{equation*}
		f(x)=\int_x^1e^{\lambda(x-y)}g(y)dy.
	\end{equation*}
	This operator is bounded on $L^2[0,1],$ and thus $R(\lambda,-A)g(x)=\int_x^1e^{\lambda(x-y)}g(y)dy$ is bounded
	for every $\lambda\in\C.$ Therefore $\sigma(A)=\emptyset\subset\Sigma_k$ for all $k>0$ (observe that $A$ is unbounded). Moreover,
	if $t\geq 1$ then $[t,1]$ is empty set, which implies that $\|T(t)f\|=0$ for every $f\in L^2[0,1].$ Thus, the hypothesis {\bf (H)} holds with any $\omega>0.$ But, for any $k\geq 1,$ $T(k)=0$ and hence $e^{-sT(k)}=I.$ Thus, the integral $\int_0^\infty\frac{e^{-s}f-f}{s}ds$ diverges for every $f\neq 0,$ that is, $\D_{\log}(T(k))=\{0\}$ and $T(k)$ does not admit a Frullani logarithm, although $-kA$ is perfectly well defined.
\end{example}

\section{The logarithm with  polynomial resolvent growth}\label{Sect5}

In the proof of Theorem \ref{Th2.0} the hypothesis $\omega_0(T)<0$ was used only to identify the Laplace transform of the semigroup with the resolvent operator. The identification remains valid under considerably weaker assumptions, although its proof requires a single application of analytic continuation.

For generators, the nonnegativity hypothesis of the classical theory takes a purely spectral form.

\begin{lemma}\label{Lemma9}
	Let $-A$ generate a $C_0$-semigroup $\{T(t)\}_{t\geq 0}.$ Then $A$ is nonnegative if and only if $\sigma(A)\cap(-\infty,0]=\emptyset.$
\end{lemma}
\begin{proof}
	Necessity is trivial. Conversely, suppose $(-\infty,0]\subset\rho(A)$ and fix $M\geq 1$ and $\omega>0$ with $\|T(t)\|\leq Me^{\omega t}$ for all $t\geq 0.$ By the Hille-Yosida
	estimates, $\|(\lambda+A)^{-1}\|\leq M/(\lambda-\omega)$ for $\lambda>\omega,$ which
	gives $\|(\lambda+A)^{-1}\|\leq 2M/\lambda\leq 4M/(1+\lambda)$ for $\lambda\geq \max\{2\omega,1\},$ and $\lambda\mapsto(\lambda+A)^{-1}$ is
	norm-continuous, hence bounded, on the compact set $[0,\max\{2\omega,1\}]$. Combining,
	$\|(\lambda+A)^{-1}\|\leq M'/(1+\lambda)$ for $\lambda\geq 0.$
\end{proof}

\begin{proposition}\label{Prop2}
	Let $-A$ generate a $C_0$-semigroup $\{T(t)\}_{t\geq 0}$ with $\C_+\subseteq\rho(-A),$ and let $x\in\D_{\log}(A).$
	Then for every $\lambda\in\C_+$ the integral $\int_0^\infty e^{-\lambda t}T(t)xdt$ converges
	absolutely and equals $(\lambda+A)^{-1}x.$ Consequently the conclusion (2) of
	Theorem \ref{Th2.0} holds. Moreover, if $A$ is nonnegative, then $L_F\subseteq\log_N(A)$ and $L_F$ is closable; if, in addition, $\D_{\log}(A)$ is dense in $X,$ then $A$ admits a Frullani logarithm,  $D(\log_F(A))\subseteq D(\log_N(A))$ and $\log_N(A)x=\log_F(A)x$ for all $x\in D(\log_F(A)).$
\end{proposition}
\begin{proof}
	First, we split the integral at $t=1$. On $[0,1]$ the integrand is continuous and therefore, $M_1:=\sup_{t\in[0,1]}\|e^{-\lambda t} T(t)x\|<\infty.$ On
	$[1,\infty)$, using $e^{-\lambda t}\le e^{-({\rm Re}\lambda)t}$ and
	$\sup_{t\geq1}te^{-({\rm Re}\lambda)t}<\infty$ for ${\rm Re}\lambda>0,$ we get
	\begin{equation*}
		\int_1^\infty|e^{-\lambda t}|\|T(t)x\|dt
		\le\left(\sup_{t\ge1}t\,e^{-({\rm Re}\lambda)t}\right)\int_1^\infty\|T(t)x\|\frac{dt}{t}<\infty,
	\end{equation*}
	where the last integral is finite because $x\in\D_{\log}\subseteq\mathcal{S}.$

	Now, we write $F(\lambda):=\int_0^\infty e^{-\lambda t}T(t)xdt.$ Then $F$ is holomorphic on $\C_+.$ The map
	$\lambda\mapsto(\lambda+A)^{-1}x$ is holomorphic on $\C_+$ as well, by hypothesis. Additionally, the two agree on
	the half-plane $\{{\rm Re}\lambda>\omega_0(T)\},$ where the Laplace representation of the
	resolvent applies. Since that half-plane has an accumulation point in $\C_+,$ and as $\C_+$ is
	connected, analytic continuation gives $F(\lambda)=(\lambda+A)^{-1}x$ for all $\lambda\in\C_+.$
	
	Since $\int_0^\infty e^{-\lambda t}T(t)xdt=(\lambda+A)^{-1}x$ for any $\lambda\in\C_+,$ we may proceed to the proof of Theorem \ref{Th2.0} to obtain 
	\begin{equation*}
		L_Fx=\int_0^\infty\left[\int_0^\infty e^{-\lambda t}\bigl(e^{-t}x-T(t)x\bigr)dt\right]d\lambda =\int_0^\infty\Bigl(\frac{1}{1+\lambda}\,x-(\lambda+A)^{-1}x\Bigr)d\lambda.
	\end{equation*} 
	Finally, the right-hand side converges absolutely, because
	\begin{equation}\label{Eq6.2}
		\int_0^\infty\left\|\frac{x}{1+\lambda}-(\lambda+A)^{-1}x\right\|d\lambda
		\leq \int_0^\infty\frac{\|e^{-t}x-T(t)x\|}{t}\,dt\ <\ \infty, \quad \mbox{for any}\quad x\in \D_{\log}(A).
	\end{equation}

	Suppose now that $A$ is nonnegative. Since the resolvent integral converges absolutely at $x,$ by \eqref{Eq6.2}, the
	Lemma \ref{Lemma10} implies that $x\in D(\log_N(A))$ and $\log_N(A)x=L_Fx.$  (Recall that $A$ is densely defined, because $-A$ is the generator of a $C_0$-semigroup.) As this holds for every $x$ in $D(L_F)=\D_{\log}(A),$ we obtain $L_F\subseteq\log_N(A)$ and, as in the proof of Theorem \ref{Th2.0}(3), that $L_F$ is a closable operator. If $\D_{\log}(A)$ is dense, then $\log_F(A)=\overline{L_F}\subseteq\log_N(A),$ that is, $D(\log_F(A))\subseteq D(\log_N(A))$ and $\log_N(A)x=\log_F(A)x$ for all $x\in D(\log_F(A)).$
	
\end{proof}

The next Corollary gives different conditions on the Banach space $X$ and on the $C_0$-semigroup where the generator $A$ is typically unbounded. The class of operators in the next result lies outside {\bf (H)} precisely
because $\omega_0(T)$ may be positive.

\begin{corollary}\label{Corollary3}
	Let $X$ have Fourier type $p\in[1,2]$, let $-A$ generate a $C_0$-semigroup $\{T(t)\}_{t\geq 0}$ with
	$\C_+\subseteq\rho(-A).$ Suppose that
	\begin{equation*}
		\|(\lambda+A)^{-1}\|\le C\bigl(1+|\lambda|\bigr)^{\beta}\quad \lambda\in\C_+,
	\end{equation*}
	for some $\beta>0.$ Then $A$ is nonnegative, $\D_{\log}(A)$ is dense, $L_F$ is closable, and
	\begin{equation*}
		D(\log_F(A))\subseteq D(\log_N(A)),\quad \mbox{and} \quad \log_N(A)x=\log_F(A)x\quad \mbox{for all}\quad x\in D(\log_F(A)).
	\end{equation*}
\end{corollary}

\begin{proof}
	
	We first notice that the hypothesis is stated on the
	open half-plane, but it forces the closed one. In fact, let $\lambda_0\in i\R$ and let
	$\lambda\in\C_+$ tend to $\lambda_0.$ For $\lambda\in\rho(-A)$,
	\begin{equation*}
		\operatorname{dist}\bigl(\lambda,\sigma(-A)\bigr)\ \ge\ \frac{1}{\|(\lambda+A)^{-1}\|}
		\ \ge\ \frac{1}{C\bigl(1+|\lambda|\bigr)^{\beta}},
	\end{equation*}
	and the right-hand side is bounded below by some $\delta>0$ for $\lambda$ near $\lambda_0$. Hence
	$B(\lambda,\delta)\subseteq\rho(-A)$, and letting $\lambda\to\lambda_0$ gives
	$\lambda_0\in\rho(-A)$. Therefore $\overline{\C_+}\subseteq\rho(-A).$ In particular, $0\in\rho(-A)$ and thus
	\begin{equation}\label{Eq6.3}
		(-\infty,0]\subset\rho(A).
	\end{equation}
	To obtain the decay, fix $M\geq 1$
	and $\omega\in\R$ with $\|T(t)\|\leq Me^{\omega t}.$ Let $\Lambda:=\max\{2\omega,1\}.$ For
	$\lambda>\max\{\omega,0\}$ the Hille-Yosida theorem gives
	$\|(\lambda+A)^{-1}\|\leq	 M/(\lambda-\omega),$ so for $\lambda\geq\Lambda$ we have
	$\lambda-\omega\ge\lambda/2$ and hence
	\begin{equation*}
		\|(\lambda+A)^{-1}\|\leq\frac{2M}{\lambda}\leq\frac{4M}{1+\lambda},
	\end{equation*}
	where, in the last inequality we use that $1+\lambda\leq 2\lambda$ for $\lambda\geq1.$ On the other hand, $[0,\Lambda]$ is
	a compact subset of $\rho(-A)$ by \eqref{Eq6.3}, on which
	$\lambda\mapsto(\lambda+A)^{-1}$ is holomorphic and therefore bounded. Hence, we can find a constant $K$ such that
	$\|(\lambda+A)^{-1}\|\leq K\leq K(1+\Lambda)/(1+\lambda)$ for $\lambda\in[0,\Lambda].$ Combining,
	\begin{equation*}
		\|(\lambda+A)^{-1}\|\le\frac{M'}{1+\lambda}\quad(\lambda\ge0),
		\qquad M':=\max\left\{K(1+\Lambda),4M\right\}.
	\end{equation*}
	We conclude that $A$ is a nonnegative operator.

	Now, let $\rho>0$ be fixed and set $\tau:=(\rho+1)\beta+\frac{1}{p}-\frac{1}{p'}$. Since $\rho>0,$ by \cite[Theorem 1.1]{De-Ro-Ve-24} (applied to the generator $-A$) there exists a $C_{\rho}\geq 0$ such that
	\begin{equation*}
		\|T(t)x\|_{X}\leq C_{\rho}t^{-\rho}\|x\|_{D(A^\tau)},
	\end{equation*}
	for all $t\geq 1$ and $x\in D(A^\tau).$ Hence,
	\begin{equation*}
		\int_1^\infty \frac{\|T(t)x\|}{t}dt\leq C_\rho\|x\|_{D(A^\tau)} \int_1^\infty t^{-\rho-1}dt=\frac{C_\rho}{\rho}\|x\|_{D(A^\tau)}<\infty.
	\end{equation*} This means that $D(A^\tau)\subset \mathcal{S}.$

	Now fix an integer $l>\max\{1,\tau\}.$ Then, by
	Proposition \ref{Prop2.1},
	$D(A^{l})\subseteq D(A)\subseteq\D_0.$ As $A$ is nonnegative with $0\in\rho(A)$ we have that the
	negative fractional power $A^{\tau-l}$ is bounded and $A^{\tau}x=A^{\tau-l}A^{l}x$ for
	$x\in D(A^{l}).$ This means that 
	$D(A^{l})\subseteq D(A^{\tau})\subseteq\mathcal{S}.$ Therefore, $D(A^l)\subseteq\D_{\log}(A)=\mathcal{S}\cap \D_0.$
	
	Since $D(A^l)$ is dense in $X,$ we conclude that $\D_{\log}(A)$ is dense in $X.$	Finally, as $A$ is nonnegative with $\C_+\subseteq\rho(-A),$ we obtain the result by Proposition \ref{Prop2}.

\end{proof}

\section{An example: logarithmic Laplacian}\label{Sect6}

H. Chen and T. Weth \cite{Ch-We-19} considered the logarithmic Laplacian, $\log(-\Delta)$ on the space $X=L^2(\R^N),$ which is defined, formally, as $\log(-\Delta):=\partial_s ((-\Delta)^s)|_{s=0}.$ More recently, R. Chen \cite{Ch-25} and A. Biswas, J. Groszkiewicz and P. R. Stinga \cite{Bi-Gr-St-26}, find an integral expression for $\log(-\Delta)$ using a Frullani representation. 

On the space $X=L^2(\R^N),$ define $A:=-\Delta.$ Then $-A=\Delta$ generates the heat semigroup
$T(t)=e^{t\Delta}$ given by convolution with the Gauss-Weierstrass kernel
\begin{equation*}
	G_t(z)=(4\pi t)^{-N/2}e^{-|z|^2/4t},\qquad \int_{\R^N}G_t(z)dz=1\quad \mbox{for all}\quad t>0.
\end{equation*}
Observe that on the Fourier setting, $A$ is multiplication by $|\xi|^2$ and $T(t)$ is multiplication by $e^{-t|\xi|^2}.$

For $\varepsilon>0$ we denote by $H^{\varepsilon}(\R^N)$ the (inhomogeneous) Sobolev space
\begin{equation*}
	H^{\varepsilon}(\R^N):=\Bigl\{u\in L^2(\R^N): \|u\|_{H^\varepsilon}^2:=\int_{\R^N}(1+|\xi|^2)^{\varepsilon}|\widehat u(\xi)|^2d\xi<\infty\Bigr\}.
\end{equation*}
Since $|\xi|^{2\varepsilon}\leq(1+|\xi|^2)^{\varepsilon},$ we have $\int_{\R^N}|\xi|^{2\varepsilon}|\widehat u(\xi)|^2d\xi\leq\|u\|_{H^\varepsilon}^2$ for $u\in H^{\varepsilon}(\R^N).$ Moreover, for $0<\varepsilon<1$ and $u\in L^2(\R^N),$ the Gagliardo characterization (see \cite[Proposition 3.4]{Di-Pa-Va-12}) gives
\begin{equation}\label{EqGagliardo}
	\int_{\R^N}|\xi|^{2\varepsilon}|\widehat u(\xi)|^2d\xi=c_{N,\varepsilon}\int_{\R^N}\frac{\|u(\cdot+h)-u\|_{L^2}^2}{|h|^{N+2\varepsilon}}dh,
\end{equation}
for some constant $c_{N,\varepsilon}>0$ depending only on $N$ and $\varepsilon.$ In particular, $u\in H^{\varepsilon}(\R^N)$ if and only if the right-hand side of \eqref{EqGagliardo} is finite.

We note first that {\bf (H)} fails. In fact, as $\sigma(A)=[0,\infty)$ we have $0\in\sigma(A)$ and
$\omega_0(T)=0.$ Therefore, neither Theorem \ref{Th2.0} nor Corollary \ref{Corollary1} applies. But, what does
apply is Definition \ref{Def1}, and we will show that both conditions (a) and (b) in that definition  hold.

\begin{proposition}\label{Prop11}
	With $A=-\Delta$ on $L^2(\R^N)$, the set $\D_{\log}(A)$ is dense and $L_F$ is closable. Hence $A$
	admits a Frullani logarithm, and on the Fourier setting
	\begin{equation*}
		\widehat{L_Fu}(\xi)=\bigl(2\log|\xi|\bigr)\widehat u(\xi),\quad u\in\D_{\log}(A).
	\end{equation*}
	Moreover, $\overline{L_F}$ is the self-adjoint operator $M$ given by the Fourier multiplier $2\log|\xi|$ with its maximal domain, that is,
	\begin{equation*}
		D(\overline{L_F})=\Bigl\{u\in L^2(\mathbb{R}^N):\ \int_{\mathbb{R}^N}\bigl(\log|\xi|\bigr)^2\bigl|\widehat u(\xi)\bigr|^2\,d\xi<\infty\Bigr\},\qquad \widehat{\overline{L_F}u}(\xi)=2\log|\xi|\;\widehat u(\xi).
	\end{equation*}
\end{proposition}

\begin{proof}
	For fixed $\xi\neq0$ we have $|\xi|^2>0$, so \eqref{Eq2} with
	$\mu=1$ and $\nu=|\xi|^2$ gives
	\begin{equation}\label{EqEx1}
		\int_0^\infty\frac{e^{-t}-e^{-t|\xi|^2}}{t}\,dt=\Log\bigl(|\xi|^2\bigr)=2\log|\xi|.
	\end{equation}
	
	Now, if $\widehat u\in L^\infty(\R^N)$ then, by Plancherel,
	\begin{equation*}
		\|T(t)u\|_{2}^{2}=\int_{\R^N}e^{-2t|\xi|^2}|\widehat u(\xi)|^{2}d\xi
		\leq\|\widehat u\|_\infty^{2}\int_{\R^N}e^{-2t|\xi|^2}d\xi
		=\|\widehat u\|_\infty^{2}\Bigl(\frac{\pi}{2t}\Bigr)^{N/2}.
	\end{equation*}
	Thus $\|T(t)u\|_{2}\leq Ct^{-N/4}$ and
	$\int_1^\infty\|T(t)u\|_2\frac{dt}{t}\leq C\int_1^\infty t^{-N/4-1}dt=\frac{4C}{N}<\infty$.
	Thus $u\in\mathcal{S}$, for every $N\geq 1.$
	
	Now, let $u\in H^{\varepsilon}(\R^N)$ with
	$\varepsilon\in(0,2]$. Using $1-e^{-s}\leq\min\{1,s\}\leq s^{\theta}$ for $\theta\in[0,1]$, $s>0$,
	with $s=t|\xi|^2$ and $\theta=\varepsilon/2,$ we have
	\begin{equation*}
		\|T(t)u-u\|_{2}^{2}=\int_{\R^N}\bigl(1-e^{-t|\xi|^2}\bigr)^{2}|\widehat u|^{2}d\xi
		\le t^{\varepsilon}\int_{\R^N}|\xi|^{2\varepsilon}|\widehat u|^{2}d\xi.
	\end{equation*}
	Hence, $\|T(t)u-u\|_2\leq t^{\varepsilon/2}\|u\|_{H^{\varepsilon}}$ and
	$\int_0^1t^{\varepsilon/2-1}dt=2/\varepsilon<\infty.$ Thus $u\in\D_0.$ Therefore, every Schwartz function belongs to $\mathcal{S}\cap \D_0.$ By Proposition \ref{Prop2.0}
	$\mathcal{S}(\R^N)\subseteq\D_{\log}(A)$ and $\D_{\log}(A)$ is dense.


	Let $M$ be the operator defined by 
	$$D(M):=\Bigl\{u\in L^2(\mathbb{R}^N):\ \int_{\mathbb{R}^N}\bigl(2\log|\xi|\bigr)^2\bigl|\hat u(\xi)\bigr|^2\,d\xi<\infty\Bigr\},\qquad \widehat{Mu}(\xi):=2\log|\xi|\;\hat u(\xi).$$
	
	Equivalently $M=\mathcal{F}^{-1}m\mathcal{F}$ with $m(\xi)=2\log|\xi|$, where $m$ acts as multiplication. As $\mathcal{F}$ is bounded it commutes
	with the Bochner integral, we have that for $u\in\D_{\log}(A)$
	\begin{equation*}
		\widehat{L_Fu}=\int_0^\infty\frac{e^{-t}\widehat u-e^{-t|\xi|^2}\widehat u}{t}dt
		\quad\mbox{in}\quad L^2(\R^N).	
	\end{equation*}
	Now, note that the truncations $\int_{1/R}^{R}$ converge to
	$\widehat{L_Fu}$ in $L^2$, thus, we can find subsequence converging almost everywhere, and by
	\eqref{EqEx1} they converge pointwise to $2\log|\xi|\widehat u(\xi)$ for every
	$\xi\neq 0.$ Hence $\widehat{L_Fu}=2\log|\xi|\widehat u$ almost everywhere, we have 
	$D(L_F)\subseteq D(M)$ and $Mu=L_Fu$ for all  $u\in D(L_F).$


	Finally, as the symbol $2\log|\xi|$ is real, $M$ is self-adjoint on its
	maximal domain, and in particular, it is a closed operator. A map admitting a closed extension is closable, so $L_F$
	is closable with $D(\overline{L_F})\subseteq D(M)$ and $Mu=\overline{L_F}u$ for every $u\in D(\overline{L_F}).$
	
	It remains to prove that $M\subseteq\overline{L_F}.$ Let $\mathcal{C}:=\{u\in L^2(\R^N):\widehat{u}\in C_c^\infty(\R^N\setminus\{0\})\}.$ If $u\in\mathcal{C},$ then $\widehat{u}$ is bounded and $|\xi|^{\varepsilon}\widehat{u}\in L^2(\R^N)$ for every $\varepsilon>0,$ and the first part of the proof shows that $u\in\mathcal{S}\cap\D_0=\D_{\log}(A).$ Thus $\mathcal{C}\subseteq D(L_F).$ Now, let $u\in D(M)$ and, for $j\geq 2,$ let $K_j:=\{\xi\in\R^N:\frac{1}{j}\leq|\xi|\leq j\}$ and $v_j\in L^2(\R^N)$ with $\widehat{v_j}=\mathbf{1}_{K_j}\widehat{u}.$ By the dominated convergence theorem, $v_j\to u$ and $Mv_j\to Mu$ in $L^2(\R^N)$ as $j\to\infty.$ For a fixed $j,$ there exist $\varphi_i\in C_c^\infty({\rm int}(K_{j+1}))$ with $\varphi_i\to \mathbf{1}_{K_j}\widehat{u}$ in $L^2(\R^N)$ as $i\to\infty,$ and since the symbol $2\log|\xi|$ is bounded on $K_{j+1},$ we also have $2\log|\xi|\varphi_i\to 2\log|\xi|\mathbf{1}_{K_j}\widehat{u}$ in $L^2(\R^N).$ Hence, the functions $u_i\in\mathcal{C}$ with $\widehat{u_i}=\varphi_i$ satisfy $u_i\to v_j$ and $L_Fu_i=Mu_i\to Mv_j.$ We conclude that $(u,Mu)$ belongs to the closure of the graph of $L_F,$ that is, $u\in D(\overline{L_F})$ and $\overline{L_F}u=Mu.$ Therefore, $\overline{L_F}=M.$
\end{proof}
Now, we write
\begin{equation*}
	\log_F(-\Delta):=\overline{L_F}.
\end{equation*}

The point of the example is that the Frullani integral reproduces the representation of
\cite[Theorem 1.1]{Ch-We-19} in a few lines, with both of its constants emerging from a single substitution.

\begin{theorem}\label{Th11}
	Let $u\in C_c^{\beta}(\R^N)$ for some $\beta>0$. Then $u\in\D_{\log}(A)$ and, for every
	$r>0$ and almost every $x\in\R^N$,
	\begin{equation*}
		\log_F(-\Delta)u(x)=c_N\int_{\R^N}\frac{u(x)\mathbf{1}_{B_r(x)}(y)-u(y)}{|x-y|^{N}}dy
		+\rho_N(r)u(x),
	\end{equation*}
	where
	\begin{equation*}
		c_N=\pi^{-N/2}\Gamma(N/2),
		\qquad
		\rho_N(r)=2\log2+\psi\left(\frac{N}{2}\right)-\gamma-2\log r ,
	\end{equation*}
	$\psi=\Gamma'/\Gamma$ is the digamma function and $\gamma$ is Euler's constant. Taking $r=1$ gives
	$\rho_N(1)=2\log2+\psi(\frac N2)-\gamma$, which is the representation of \cite[Theorem 1.1]{Ch-We-19}, and thus
	$\log_F(-\Delta)$ coincides with the logarithmic Laplacian $L_\Delta$.
\end{theorem}

\begin{proof}
	Fix $r>0$ and $x\in\R^N.$ We first study the pointwise integral
	\begin{equation*}
		\ell(x):=\int_0^\infty\frac{e^{-t}u(x)-e^{t\Delta}u(x)}{t}dt,
	\end{equation*}
	and at the end of the proof we will show that $\ell=L_Fu$ almost everywhere.
	
	Since $\int_{\R^N} G_t(z)dz=1,$ we can write
	\begin{equation*}
		e^{-t}u(x)-\left(e^{t\Delta}u\right)(x)
		=\int_{\R^N}G_t(x-y)\left(u(x)-u(y)\right)dy-\left(1-e^{-t}\right)u(x).
	\end{equation*}
	Now, we write $u(x)-u(y)=\left[u(x)\mathbf{1}_{B_r(x)}(y)-u(y)\right]
	+u(x)\mathbf{1}_{\R^N\setminus B_r(x)}(y).$ For each $t>0$ define
	\begin{equation*}
		A_t:=\int_{\R^N}G_t(x-y)\left[u(x)\mathbf{1}_{B_r(x)}(y)-u(y)\right]dy,
		\quad
		B_t:=\int_{|x-y|\geq r}G_t(x-y)dy.
	\end{equation*}
	Dividing by $t,$ we get
	\begin{equation}\label{Eq6.1}
		\frac{e^{-t}u(x)-\bigl(e^{t\Delta}u\bigr)(x)}{t}
		=\frac{A_t}{t}+u(x)\,\frac{B_t-(1-e^{-t})}{t}.
	\end{equation}
	
	Now, we will prove that $\int_0^\infty \frac{|A_t|}{t}dt<\infty.$ In fact, using the definition of $A_t$ we have, by Tonelli's theorem that
	\begin{align*}
		\int_0^\infty\frac{|A_t|}{t}dt&\leq\int_0^\infty\!\!\int_{\mathbb{R}^N}\frac{G_t(x-y)}{t}\left|u(x)\mathbf 1_{B_r(x)}(y)-u(y)\right|dydt\\
		&=\int_{\mathbb{R}^N}\left|u(x)\mathbf1_{B_r(x)}(y)-u(y)\right|\left(\int_0^\infty\frac{G_t(x-y)}{t}\,dt\right)dy\\
		&=\int_{\mathbb{R}^N}\left|u(x)\mathbf1_{B_r(x)}(y)-u(y)\right|K(x-y)dy,
	\end{align*}
	where $K(z):=\int_0^\infty\frac{G_t(z)}{t}dt$ for $z\neq 0.$
	
	Now, substitute $\varrho=|z|^2/4t$. Then $dt/t=-d\varrho/\varrho$ and
	$(4\pi t)^{-N/2}=\pi^{-N/2}(\varrho/|z|^2)^{N/2}$, so that
	\[
	K(z)=\pi^{-N/2}|z|^{-N}\int_0^\infty \varrho^{N/2}e^{-\varrho}\,\frac{d\varrho}{\varrho}
	=\pi^{-N/2}\Gamma\bigl(\tfrac N2\bigr)|z|^{-N}=c_N|z|^{-N}.
	\]
	
	Therefore,
	\begin{equation*}
		\int_0^\infty\frac{|A_t|}{t}\,dt
		\le c_N\int_{\R^N}\frac{\bigl\lvert u(x)\mathbf{1}_{B_r(x)}(y)-u(y)\bigr\rvert}{|x-y|^{N}}dy.
	\end{equation*}
	Now, we split the integral over $\R^N$ to write
	
	\begin{equation*}
		c_N\int_{\mathbb{R}^N}\frac{\bigl|u(x)\mathbf 1_{B_r(x)}(y)-u(y)\bigr|}{|x-y|^{N}}\,dy=c_N\int_{B_r(x)}\frac{|u(x)-u(y)|}{|x-y|^{N}}\,dy+c_N\int_{|x-y|\ge r}\frac{|u(y)|}{|x-y|^{N}}\,dy.
	\end{equation*}
	Next, replacing $\beta$ by $\min\{\beta,1\}
	$ if necessary, we
	may assume $\beta\in(0,1]$, so that $|u(x)-u(y)|\le[u]_\beta|x-y|^{\beta}$ with
	$[u]_\beta:=\sup_{z\neq w}|u(z)-u(w)|/|z-w|^{\beta}<\infty.$ Thus, in polar coordinates,
	\begin{equation*}
		\int_{B_r(x)}\frac{|u(x)-u(y)|}{|x-y|^{N}}\,dy
		\le[u]_\beta{\rm vol}(\mathbb{S}^{N-1})|\int_0^{r}\varrho^{\beta-1}d\varrho
		=\frac{[u]_\beta {\rm vol}(\mathbb{S}^{N-1})r^{\beta}}{\beta}<\infty,
	\end{equation*}
	because $\beta>0.$ Moreover,
	\begin{equation*}
		\int_{|x-y|\geq r}|u(y)||x-y|^{-N}dy\le r^{-N}\|u\|_{L^1}<\infty.
	\end{equation*}
	Since $c_N{\rm vol}(\mathbb{S}^{N-1})=2,$ we obtain
	\begin{equation*}
		\ \int_0^\infty\frac{|A_t|}{t}\,dt\ \le\ \frac{2\,[u]_\beta\,r^{\beta}}{\beta}+\frac{c_N\|u\|_{L^1}}{r^{N}}\ <\ \infty . 
	\end{equation*}

	Now, we prove that $\int_0^\infty\frac{|B_t-(1-e^{-t})|}{t}dt<\infty.$ In fact, we first notice that 
	$B_t=\int_{|x-y|\geq r}G_t(x-y)dy=\int_{|z|\ge r}G_t(z)dz$ by translation. Using polar coordinates and the substitution $s=\varrho^2/4t$ we get
	\begin{equation*}
		B_t=\frac{1}{\Gamma(N/2)}\Gamma\left(\frac N2,\frac{r^2}{4t}\right)=Q\left(\frac{r^2}{4t}\right),\quad \mbox{where}\quad Q(s):=\frac{\Gamma(N/2,s)}{\Gamma(N/2)}.
	\end{equation*}
	Thus $B_t-(1-e^{-t})=Q\bigl(\tfrac{r^2}{4t}\bigr)-1+e^{-t}.$
	
	Now, taking $s=r^2/4t,$ we get $t=r^2/4s,$ $\frac{dt}{t}=-\frac{ds}{s}$ and $e^{-t}=e^{-r^2/4s}.$ Therefore,
	\begin{equation*}
		\int_0^\infty\frac{\left|B_t-(1-e^{-t})\right|}{t}dt=\int_0^\infty\frac{|F_r(s)|}{s}ds,\quad \mbox{with}\quad F_r(s):=Q(s)-1+e^{-r^2/(4s)}.
	\end{equation*}

	We now find a bound for $|F_r(s)|$ over $[0,\infty).$ For $0<s\leq 1,$ the inequalities
	\begin{equation*}
		1-Q(s)=\frac{1}{\Gamma(N/2)}\int_0^s \varrho^{N/2-1}e^{-\varrho}d\varrho
		\le\frac{s^{N/2}}{\Gamma(\frac N2+1)},
		\qquad
		e^{-r^2/(4s)}\le \frac{4s}{r^{2}},
	\end{equation*}
	where, in the second one we use $e^{-x}\leq 1/x$ with $x=r^2/4s,$ give
	\begin{equation}\label{Estimate1F}
		|F_r(s)|\leq\frac{s^{N/2}}{\Gamma(\frac N2+1)}+\frac{4s}{r^{2}}\quad 0<s\leq 1.
	\end{equation}
	
	Dividing by $s$ and integrating on $(0,1],$
	\begin{equation*}
		\int_0^1\frac{|F_r(s)|}{s}\,ds\le\frac{1}{\Gamma(\frac N2+1)}\int_0^1 s^{N/2-1}ds+\frac{4}{r^2}\int_0^1 ds=\frac{2}{N\,\Gamma(\frac N2+1)}+\frac{4}{r^{2}}.
	\end{equation*}

	For $s\geq 1,$ we write
	\begin{equation*}
		F_r(s)=Q(s)-1+e^{-r^2/4s},
	\end{equation*}
	to obtain $|F_r(s)|\leq Q(s)+\left(1-e^{-r^2/4s}\right)$ because $Q(s)\geq 0$ and $1-e^{-r^2/4s}\geq 0.$
	
	Now, set $b_N:=\sup_{\varrho\geq 1}\varrho^{N/2-1}e^{-\varrho/2}.$ Then
	\begin{equation*}
		\varrho^{N/2-1}e^{-\varrho}=\left(\varrho^{N/2-1}e^{-\varrho/2}\right)\,e^{-\varrho/2}\leq b_N\,e^{-\varrho/2},
	\end{equation*}
	which implies that 
	\begin{equation*}
		Q(s)=\frac{1}{\Gamma(N/2)}\int_s^\infty\varrho^{N/2-1}e^{-\varrho}d\varrho\le\frac{b_N}{\Gamma(N/2)}\int_s^\infty e^{-\varrho/2}d\varrho=\frac{2b_N}{\Gamma(N/2)}e^{-s/2}.
	\end{equation*}
	Since the function $\varrho\mapsto\varrho^{N/2-1}e^{-\varrho/2}$ is continuous on $[1,\infty)$ and tends to $0$ at infinity, we obtain that $b_N<\infty.$
	
	Moreover, as $1-e^{-x}\leq x$ for $x\geq 0,$ we can take $x=r^2/4s$ to obtain that the function $h(x)=x-1+e^{-x}$ satisfies $h(0)=0$ and $h'(x)=1-e^{-x}\geq 0$. Hence
	\begin{equation*}
		1-e^{-r^2/4s}\le\frac{r^2}{4s}.
	\end{equation*}
	
	Therefore, for $s\in [1,\infty),$ we have
	\begin{equation}\label{Estimate2F}
		|F_r(s)|\le\frac{2b_N}{\Gamma(N/2)}e^{-s/2}+\frac{r^2}{4s}.
	\end{equation}
	Therefore
	\begin{equation*}
		\int_1^\infty\frac{|F_r(s)|}{s}\,ds\le\frac{2b_N}{\Gamma(N/2)}\int_1^\infty\frac{e^{-s/2}}{s}\,ds+\frac{r^2}{4}\int_1^\infty\frac{ds}{s^{2}}\le\frac{4b_N e^{-1/2}}{\Gamma(N/2)}+\frac{r^{2}}{4}
	\end{equation*}
	We conclude that
	\begin{equation*}
		\int_0^\infty\frac{\left|B_t-(1-e^{-t})\right|}{t}dt\leq	 \frac{2}{N\Gamma(\frac N2+1)}+\frac{4}{r^{2}}+\frac{4b_N e^{-1/2}}{\Gamma(N/2)}+\frac{r^{2}}{4}\ <\ \infty .
	\end{equation*}

	The above estimates show that the integral defining $\ell(x)$ converges absolutely for every $x\in\R^N.$ Now, integrating \eqref{Eq6.1} over $[0,\infty)$ term by term, we obtain
	\begin{equation*}
		\ell(x)=\int_0^\infty\frac{A_t}{t}dt+\rho(r)u(x),
		\quad
		\rho(r):=\int_0^\infty\frac{1}{t}\left[\int_{|z|\geq r}G_t(z)dz-\left(1-e^{-t}\right)\right]dt .
	\end{equation*}
	Using the Fubini's theorem, we get
	\begin{align*}
		\int_0^\infty\frac{A_t}{t}dt&=\int_{\mathbb{R}^N}\left[u(x)\mathbf 1_{B_r(x)}(y)-u(y)\right]\left(\int_0^\infty\frac{G_t(x-y)}{t}dt\right)dy\\
		&=\int_{\R^N}\bigl[u(x)\mathbf{1}_{B_r(x)}(y)-u(y)\bigr]K(x-y)dy,
	\end{align*}
	which gives
	\begin{equation}\label{EqLF}
		\ell(x)=\int_{\R^N}\left[u(x)\mathbf{1}_{B_r(x)}(y)-u(y)\right]K(x-y)dy+\rho(r)u(x).
	\end{equation}
	
	Now, using the definition of $B_t$ and $\rho(r)$ we can write
	\begin{equation}\label{Eqrho}
		\rho(r)=\int_0^\infty\frac{F_r(s)}{s}ds.
	\end{equation}
	As $Q(0)=1,$ $Q(\infty)=0,$ and $Q'(s)=-s^{N/2-1}e^{-s}/\Gamma(N/2),$ by \eqref{Estimate1F} and \eqref{Estimate2F} we obtain by integration by parts that
	\begin{equation*}
		\rho(r)=-\int_0^\infty F_r'(s)\log sds,\quad \mbox{where}\quad F_r'(s)=-\frac{s^{N/2-1}e^{-s}}{\Gamma(N/2)}+\frac{r^{2}}{4s^{2}}e^{-r^2/(4s)}.
	\end{equation*}
	Now, we observe that the first term in $F'_r$ contributes
	\begin{equation*}
		\frac{1}{\Gamma(N/2)}\int_0^\infty s^{N/2-1}e^{-s}\log s\,ds
		=\frac{\Gamma'(N/2)}{\Gamma(N/2)}=\psi\left(\tfrac N2\right),
	\end{equation*}
	independently of $r.$ For the second, substitute $v=r^2/4s$, so that
	$\frac{r^{2}}{4s^{2}}ds=-dv$ and $\log s=2\log r-\log(4v),$ which implies that
	\begin{align*}
		\int_0^\infty\frac{r^{2}}{4s^{2}}e^{-r^2/(4s)}\log s ds
		&=\int_0^\infty e^{-v}\left(2\log r-\log(4v)\right)dv\\
		&=2\log r-\log4-\Gamma'(1)=2\log r-2\log2+\gamma.
	\end{align*}
	Therefore
	\begin{equation*}
		\rho(r)=\psi\bigl(\tfrac N2\bigr)-\bigl(2\log r-2\log2+\gamma\bigr)
		=2\log2+\psi\bigl(\tfrac N2\bigr)-\gamma-2\log r=\rho_N(r).
	\end{equation*}
	
	Substituting $K(x-y)=c_N|x-y|^{-N}$ and $\rho(r)=\rho_N(r)$ into
	\eqref{EqLF}, we have
	\begin{equation*}
		\ell(x)=c_N\int_{\R^N}\frac{u(x)\mathbf{1}_{B_r(x)}(y)-u(y)}{|x-y|^{N}}dy+\rho_N(r)u(x) .
	\end{equation*}

	It remains to see that $u\in\D_{\log}(A).$ Indeed, $u$ is bounded with compact
	support, so $u\in L^1\cap L^2$ and $\widehat u$ is bounded with
	$\|\widehat u\|_\infty\leq\|u\|_{L^1}$, whence $u\in\mathcal{S}$ as in the proof of Proposition \ref{Prop11}. And $|u(z)-u(w)|\leq[u]_\beta|z-w|^{\beta}$ together with compact support
	gives $\|u(\cdot+h)-u\|_{L^2}\leq C|h|^{\beta},$ so that
	$u\in B^{\beta}_{2,\infty}\subset H^{\varepsilon}(\R^N)$ for every $\varepsilon<\beta,$ whence
	$u\in\D_0$ similarly to the proof of Proposition \ref{Prop11}. By Proposition \ref{Prop2.0},
	$u\in\D_0\cap\mathcal{S}=\D_{\log}(A).$
	
	Next, we show that $L_Fu(x)=\ell(x)$ for almost every $x\in\R^N.$ Let $g(t,x):=\frac{e^{-t}u(x)-e^{t\Delta}u(x)}{t},$ which is a continuous function on $(0,\infty)\times\R^N.$ Since $u\in\D_{\log}(A),$ we have $\int_0^\infty\|g(t,\cdot)\|_{L^2}dt<\infty,$ and $L_Fu=\int_0^\infty g(t,\cdot)dt$ as a Bochner integral in $L^2(\R^N).$ Let $\phi\in C_c(\R^N).$ By the Cauchy-Schwarz inequality,
	\begin{equation*}
		\int_0^\infty\int_{\R^N}|g(t,x)||\phi(x)|dxdt\leq\|\phi\|_{L^2}\int_0^\infty\|g(t,\cdot)\|_{L^2}dt<\infty.
	\end{equation*}
	As the bounded functional $v\mapsto\int_{\R^N}v(x)\phi(x)dx$ commutes with the Bochner integral, Fubini's theorem gives
	\begin{equation*}
		\int_{\R^N}L_Fu(x)\phi(x)dx=\int_0^\infty\int_{\R^N}g(t,x)\phi(x)dxdt=\int_{\R^N}\left(\int_0^\infty g(t,x)dt\right)\phi(x)dx=\int_{\R^N}\ell(x)\phi(x)dx.
	\end{equation*}
	Since $\phi\in C_c(\R^N)$ is arbitrary and $\ell$ is locally integrable (by Fubini's theorem applied to $|g(t,x)|\mathbf{1}_{E}(x)$ for compact sets $E$), we conclude that $L_Fu=\ell$ almost everywhere.
	
	Finally, $\log_F(-\Delta)=\overline{L_F}$ extends $L_F$ and $u\in D(L_F)=\D_{\log}(A),$ so
	$\log_F(-\Delta)u=L_Fu=\ell$ almost everywhere, and the displayed formula is the one asserted.
\end{proof}

Let $s>0.$ The fractional Laplacian on $X=L^2(\R^N)$ is the Fourier multiplier
\begin{equation*}
	D\bigl((-\Delta)^s\bigr):=\Bigl\{u\in L^2(\R^N): \int_{\R^N}|\xi|^{4s}|\widehat u(\xi)|^2d\xi<\infty\Bigr\},\qquad \widehat{(-\Delta)^su}(\xi):=|\xi|^{2s}\widehat u(\xi).
\end{equation*}
We write $A_s:=(-\Delta)^s,$ so that $A_1=A=-\Delta.$ Since the symbol $|\xi|^{2s}$ is nonnegative, $-A_s$ generates the contraction semigroup $\{T_s(t)\}_{t\geq 0}$ given on the Fourier side by multiplication by $e^{-t|\xi|^{2s}}.$ As in the case $s=1,$ we have $\sigma(A_s)=[0,\infty),$ so that {\bf (H)} fails and Theorem \ref{Th2.0} does not apply. We denote by $L_F^{(s)}$ and $\D_{\log}(A_s)$ the operator and the domain of Definition \ref{Def1} associated to $A_s.$

\begin{theorem}\label{ThFracLap}
	Let $s>0.$ Then $A_s=(-\Delta)^s$ admits a Frullani logarithm and
	\begin{equation}\label{EqFracLog}
		\log_F\bigl((-\Delta)^s\bigr)=s\,\log_F(-\Delta).
	\end{equation}
	That is, $D(\log_F((-\Delta)^s))=D(\log_F(-\Delta))$ and $\log_F((-\Delta)^s)$ is the Fourier multiplier with symbol $2s\log|\xi|,$
	\begin{equation*}
		\widehat{\log_F((-\Delta)^s)u}(\xi)=2s\log|\xi|\;\widehat u(\xi),\quad u\in D(\log_F(-\Delta)).
	\end{equation*}
	Moreover, if $u\in C_c^{\beta}(\R^N)$ for some $\beta>0,$ then $u\in\D_{\log}(A_s)$ and, for every $r>0$ and almost every $x\in\R^N,$
	\begin{equation}\label{EqFracPointwise}
		\begin{aligned}
			\log_F\bigl((-\Delta)^s\bigr)u(x)&=\int_0^\infty\frac{e^{-t}u(x)-T_s(t)u(x)}{t}dt\\
			&=s\,c_N\int_{\R^N}\frac{u(x)\mathbf{1}_{B_r(x)}(y)-u(y)}{|x-y|^{N}}dy+s\,\rho_N(r)u(x),
		\end{aligned}
	\end{equation}
	where $c_N$ and $\rho_N(r)$ are the constants of Theorem \ref{Th11}.
\end{theorem}

\begin{proof}
	We follow the proof of Proposition \ref{Prop11}, replacing $|\xi|^2$ by $|\xi|^{2s}.$ 
	
	We first describe a subset of $\D_{\log}(A_s).$ Let $u\in L^2(\R^N)$ with $\widehat u\in L^\infty(\R^N)$ and $u\in H^{\varepsilon}(\R^N)$ for some $\varepsilon>0.$ We claim that $u\in\D_{\log}(A_s).$ By Plancherel and the change of variable $\xi=t^{-1/(2s)}\eta,$
	\begin{equation*}
		\|T_s(t)u\|_2^2\leq\|\widehat u\|_\infty^2\int_{\R^N}e^{-2t|\xi|^{2s}}d\xi=\|\widehat u\|_\infty^2\,t^{-\frac{N}{2s}}\int_{\R^N}e^{-2|\eta|^{2s}}d\eta,\quad t>0.
	\end{equation*}
	Thus $\|T_s(t)u\|_2\leq Ct^{-N/(4s)}$ and $\int_1^\infty\|T_s(t)u\|_2\frac{dt}{t}<\infty,$ that is, $u\in\mathcal{S}.$ Now, let $\vartheta:=\min\{1,\frac{\varepsilon}{2s}\}\in(0,1].$ Using $1-e^{-a}\leq\min\{1,a\}\leq a^{\vartheta}$ for $a>0$ with $a=t|\xi|^{2s},$ and $|\xi|^{2s\vartheta}\leq(1+|\xi|^2)^{\varepsilon/2}$ (because $2s\vartheta\leq\varepsilon$), we get
	\begin{equation*}
		\|T_s(t)u-u\|_2^2=\int_{\R^N}\bigl(1-e^{-t|\xi|^{2s}}\bigr)^2|\widehat u(\xi)|^2d\xi\leq t^{2\vartheta}\int_{\R^N}(1+|\xi|^2)^{\varepsilon}|\widehat u(\xi)|^2d\xi=t^{2\vartheta}\|u\|_{H^\varepsilon}^2.
	\end{equation*}
	Hence $\int_0^1\|T_s(t)u-u\|_2\frac{dt}{t}\leq\|u\|_{H^\varepsilon}\int_0^1t^{\vartheta-1}dt<\infty,$ and $u\in\D_0.$ By Proposition \ref{Prop2.0}, $u\in\mathcal{S}\cap\D_0=\D_{\log}(A_s).$ In particular, the Schwartz class $\mathcal{S}(\R^N)$ is contained in $\D_{\log}(A_s),$ and $\D_{\log}(A_s)$ is dense in $L^2(\R^N).$ The same holds for the class $\mathcal{C}=\{u\in L^2(\R^N):\widehat{u}\in C_c^\infty(\R^N\setminus\{0\})\}$ used in the proof of Proposition \ref{Prop11}.
	
	Next, we identify the symbol of $L_F^{(s)}$ and show that it is closable. Let $M_s$ be the Fourier multiplier with symbol $2s\log|\xi|$ and maximal domain, that is,
	\begin{equation*}
		D(M_s):=\Bigl\{u\in L^2(\R^N): \int_{\R^N}\bigl(2s\log|\xi|\bigr)^2|\widehat u(\xi)|^2d\xi<\infty\Bigr\},\qquad \widehat{M_su}(\xi):=2s\log|\xi|\;\widehat u(\xi).
	\end{equation*}
	Since $s>0,$ we have $D(M_s)=D(M)$ and $M_s=sM,$ where $M=\log_F(-\Delta)$ is the operator of Proposition \ref{Prop11}. For $\xi\neq 0,$ the identity \eqref{Eq2} with $\mu=1$ and $\nu=|\xi|^{2s}$ gives
	\begin{equation*}
		\int_0^\infty\frac{e^{-t}-e^{-t|\xi|^{2s}}}{t}dt=\log\bigl(|\xi|^{2s}\bigr)=2s\log|\xi|.
	\end{equation*}
	Let $u\in\D_{\log}(A_s).$ Since the Fourier transform is bounded on $L^2(\R^N),$ it commutes with the Bochner integral, and the truncated integrals $\int_{1/R}^R$ converge to $\widehat{L_F^{(s)}u}$ in $L^2(\R^N)$ as $R\to\infty.$ A subsequence converges almost everywhere, while, by the scalar identity above, the truncations converge to $2s\log|\xi|\,\widehat u(\xi)$ for every $\xi\neq 0.$ Hence $\widehat{L_F^{(s)}u}=2s\log|\xi|\,\widehat u$ almost everywhere, that is, $L_F^{(s)}\subseteq M_s.$ As the symbol is real, $M_s$ is self-adjoint and, in particular, closed. Therefore $L_F^{(s)}$ is closable and $\overline{L_F^{(s)}}\subseteq M_s.$ Since $\D_{\log}(A_s)$ is dense, by Definition \ref{Def1} $A_s$ admits a Frullani logarithm.
	
	It remains to identify the closure of $L_F^{(s)}.$ As shown above, $\mathcal{C}\subseteq\D_{\log}(A_s)$ and $L_F^{(s)}u=M_su$ for $u\in\mathcal{C}.$ Let $u\in D(M_s)$ and let $v_j,$ $K_j$ and $u_i\in\mathcal{C}$ be as in the last part of the proof of Proposition \ref{Prop11}. By the dominated convergence theorem, $v_j\to u$ and $M_sv_j\to M_su.$ Since the symbol $2s\log|\xi|$ is bounded on $K_{j+1},$ we also have $u_i\to v_j$ and $L_F^{(s)}u_i=M_su_i\to M_sv_j$ as $i\to\infty.$ Hence $(u,M_su)$ lies in the closure of the graph of $L_F^{(s)},$ and $M_s\subseteq\overline{L_F^{(s)}}.$ We conclude that
	\begin{equation*}
		\log_F\bigl((-\Delta)^s\bigr)=\overline{L_F^{(s)}}=M_s=sM=s\log_F(-\Delta).
	\end{equation*}
	
	Finally, we prove the pointwise formula. Let $u\in C_c^{\beta}(\R^N)$ with $\beta>0.$ As shown at the end of the proof of Theorem \ref{Th11}, $\widehat u$ is bounded and $u\in H^{\varepsilon}(\R^N)$ for every $\varepsilon\in(0,\min\{\beta,1\}).$ By the first part of the proof, $u\in\D_{\log}(A_s)$ and therefore
	\begin{equation*}
		\log_F\bigl((-\Delta)^s\bigr)u=L_F^{(s)}u=\int_0^\infty\frac{e^{-t}u-T_s(t)u}{t}dt\quad\mbox{in}\quad L^2(\R^N).
	\end{equation*}
	The identification of this Bochner integral with the pointwise integral almost everywhere is proved exactly as in Theorem \ref{Th11}, replacing $e^{t\Delta}$ by $T_s(t).$ On the other hand, by \eqref{EqFracLog} and Theorem \ref{Th11}, $\log_F((-\Delta)^s)u=s\log_F(-\Delta)u$ is given almost everywhere by $s$ times the right-hand side of the formula in Theorem \ref{Th11}. This proves \eqref{EqFracPointwise}.
\end{proof}


\end{document}